\documentclass[11pt, leqno]{article}

\usepackage{lipsum}
\usepackage{fancyhdr}
\usepackage{booktabs}
\usepackage{array}
\usepackage{amssymb}
\usepackage{parskip}
\usepackage{hyperref}
\usepackage{enumitem}
\usepackage{mathtools} 
\usepackage{xparse,textcomp}
\usepackage{graphicx}
\usepackage{xcolor}
\usepackage{comment}
\usepackage{hyperref}
\usepackage{amsmath}

\usepackage{amsmath}
\newcommand{\cA}{\mathcal{A}}

\newcommand{\dcp}{\mathbf{D}_{cP}}
\def \A{\mathcal{A}}

\def \C{\mathcal{C}}
\def \vol{\mathrm{vol}}

\usepackage{etoolbox}
\AtBeginDocument{%
  \setlength{\belowdisplayskip}{4pt plus 1pt minus 1pt}%
  \setlength{\belowdisplayshortskip}{2pt plus 1pt minus 1pt}%
}

\usepackage[lofdepth,lotdepth]{subfig}

\usepackage{cite}

\usepackage{parskip}

\usepackage{algorithm} 
\usepackage{algpseudocode}
\newcommand{\R}{\mathbb R}

\usepackage{amsthm}
\makeatletter

\usepackage[belowskip=-30pt,aboveskip=10pt]{caption} 
\usepackage{amsfonts}
\usepackage{amsopn}

\usepackage{amssymb}

\renewcommand\section{\leftskip 0pt\@startsection {section}{1}{\z@}%
	{-3.5ex \@plus -1ex \@minus -.2ex}%
	{2.3ex \@plus.2ex}%
	{\normalfont\Large\bfseries}}

\renewcommand\subsection{\leftskip 0pt\@startsection{subsection}{2}{\z@}%
	{-3.25ex\@plus -1ex \@minus -.2ex}%
	{1.5ex \@plus.2ex}%
	{\normalfont\large\bfseries}}

\renewcommand\subsubsection{\leftskip 0pt\@startsection{subsubsection}{3}{\z@}%
	{-3.25ex\@plus -1ex \@minus -.2ex}%
	{1.5ex \@plus .2ex}%
	{\normalfont\large\bfseries}}
\usepackage{graphicx}
\usepackage{microtype}

\usepackage[T1]{fontenc}
\usepackage{authblk}
\usepackage[margin=1.15in]{geometry}
\usepackage{amsmath,amssymb,amsthm,mathtools,booktabs,longtable,array}
\usepackage{dsfont,cite,microtype,hyperref}

\usepackage{amsmath}
\usepackage{amsthm}

\theoremstyle{definition}
\newtheorem{Definition}{Definition}

\newtheorem{Theorem}{Theorem}[section]
\newtheorem{Lemma}[Theorem]{Lemma}

\theoremstyle{remark}

\begin{document}
	
\title{ \centering{Propagate Till You Make It: Fine Shape Registration via Horizontal Random Walks in Shape Space}}

\author{Shira Faigenbaum-Golovin${^{1}}$, Alex Winn${^{2}}$, Doug Boyer${^3}$
 Ingrid Daubechies${^4}$ \\
 \small{${^1}$ Department of Mathematics, Bar-Ilan University }
	\small{${^2}$ Biological \& Biomedical Sciences Program, UNC }
	\\
    \small{${^3}$ Department of Evolutionary Anthropology, Duke University}
	\\
	\small{${^4}$ Department of Mathematics, Duke University}
	\\
}

\maketitle
\begin{abstract}

Given a collection of shapes that share similar features but with subtle geometric variations, establishing consistent correspondence across the collection is challenging. Existing registration methods typically rely on pairwise alignment, treating shapes independently, overlooking the intrinsic relationships within the collection. Moreover, by restricting correspondences to existing sampled points, they may miss more accurate correspondences lying between sample. In this paper, we introduce \emph{Iteratively Reweighted Shape Registration via Horizontal Random Walks} (IRSR), a framework that shifts the registration problem from individual shapes to the geometry of the shape space as a whole. Building on Horizontal Diffusion Maps (HDM), IRSR exploits a joint spectral representation that captures both within-shape geometry and cross-shape relationships. Through an iterative projection and weighted pull-back procedure, the method generates new sampling points on each shape while simultaneously refining the learned shape-space geometry. This establishes a feedback mechanism in which improved registration leads to a refined representation of the shape space, which, in turn, guides subsequent registration. On the theoretical side, we study the spectral convergence of HDM and establish perturbation bounds for its spectral representation. We characterize how geometric and sampling perturbations affect the learned shape-space coordinates, providing a mathematical foundation for the iterative registration framework.

We first demonstrate the method on a synthetic model and then investigate its properties on a manifold of ellipses with varying eccentricities, equal perimeters, and different levels of sampling perturbations. This controlled setting reveals an implicit regularization property of IRSR: nearly uniform arc-length sampling is recovered and high-frequency sampling errors are attenuated without explicitly enforcing either property. We further demonstrate the importance of iteratively updating the diffusion geometry and identify a noise-dependent trade-off between interpolation accuracy and regularization. Finally, we apply IRSR to a collection of anatomical surfaces motivated by questions in evolutionary anthropology. Together, these results demonstrate how geometric correspondence, sampling regularity, and shape-space geometry can be jointly refined by exploiting the collective structure of geometric data.
\end{abstract}

\section{Introduction}

Registration is a fundamental task in shape analysis, aiming to establish meaningful correspondences between geometric objects and a common coordinate system in which their similarities, differences, and morphological variations can be systematically quantified \cite{choi2026learning}. In three-dimensional settings, registration plays a central role in applications ranging from computer graphics and computer-aided design \cite{deng2022survey} to biology and evolutionary studies, where establishing correspondences between cells or anatomical structures, such as bones and teeth, enables the characterization of morphological variation and provides insights into underlying biological and evolutionary processes \cite{choi2026learning, anaya2026registration, faigenbaum2023studying}. By enabling consistent comparisons of geometric features across shapes, registration also serves as a critical foundation for downstream tasks, including statistical shape analysis, morphological classification, and data fusion.

The formulation of shape registration is closely tied to how geometric objects are represented, with the choice of representation depending on the application and the properties of interest (see \cite{choi2026learning} for a discussion of shape representations). Common representations include point clouds, meshes, and implicit or explicit surface representations, each introducing different challenges for registration. Accordingly, registration methods may focus on estimating geometric transformations, aligning surfaces, or establishing point-to-point correspondences between shapes. These different formulations have motivated a broad range of approaches, reviewed in \cite{huang2021comprehensive, lyu2024rigid, deng2022survey}. A recent survey \cite{yang20243d} provides a retrospective analysis of three decades of 3D registration research, comparing existing methods across benchmark datasets and tracing the development of deep-learning-based approaches, particularly for pairwise coarse registration. 

In recent years the related problem of finding the optimal correspondence and distance of two distributions has been intensively studied. At times this  problem is usually addressed by calculating the optimal transport and the Wasserstein distance between two distributions \cite{cloninger2025linearized}, that will also result in the best correspondences (in our case we can view two 3D objects as distributions). Of special interest (and relevance to our method here) are the Spectral/Functional mapping methods, where the eigenbasis of the intrinsic Laplace–Beltrami operator is used for the registration problem \cite{sun2009concise, chen2023diffusionpcr, jiang2024se, jin2024multiway, torsello2011multiview}. These papers formulate registration as a denoising process to progressively refine transformations via a heat diffusion process on a shape.

\begin{figure}[H]
 \centering
	 \includegraphics[width=0.6\textwidth]{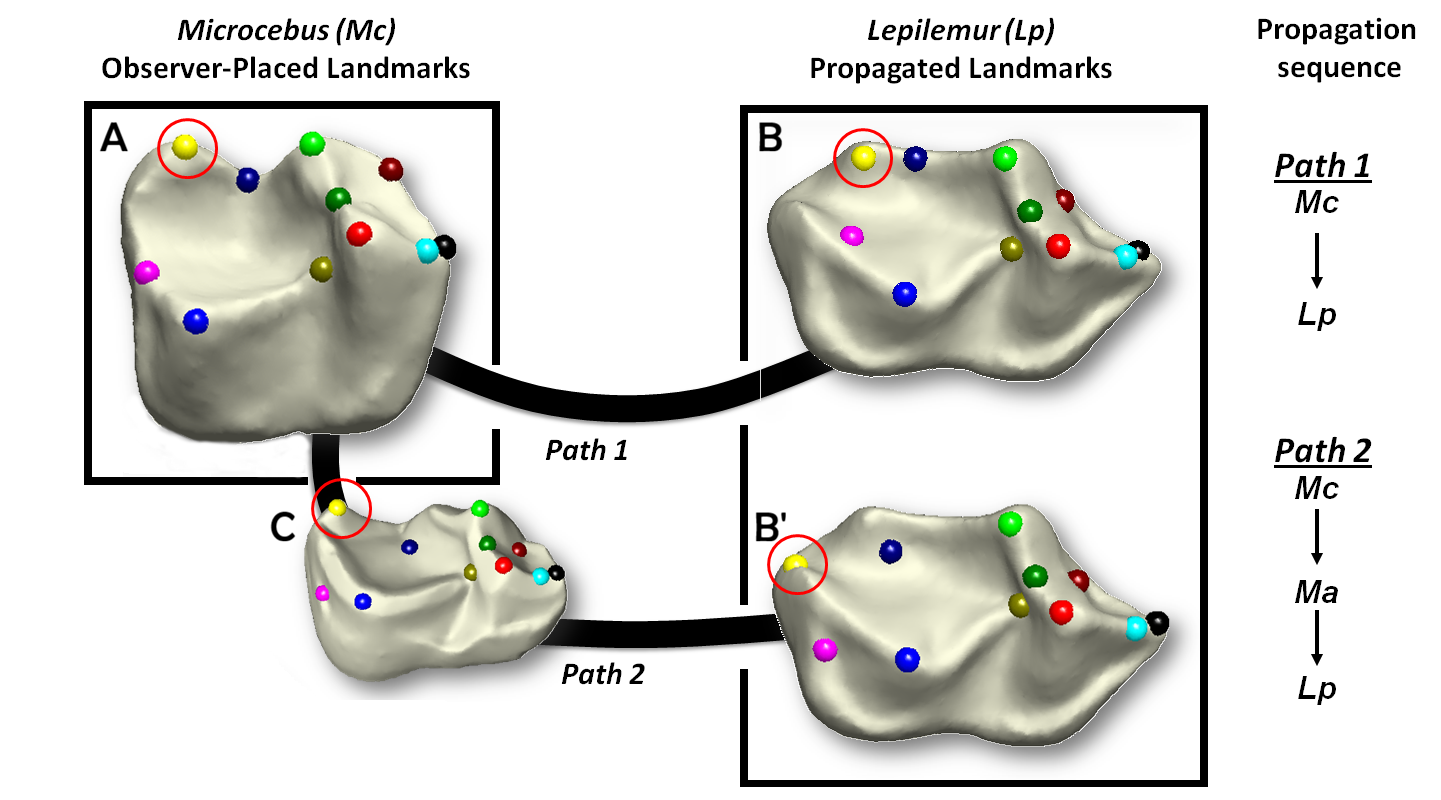}  
	\caption{\textbf{Landmark propagation and path dependence.} Landmark propagation between Microcebus and Lepilemur need not be invariant to the path taken through shape space: propagation directly from Microcebus to Lepilemur may differ from propagation through their common ancestor, Megaladapis \cite{boyer2011algorithms}. Such path dependence can lead to inconsistent correspondences and undermine the stability of pairwise registration across a collection of shapes.
}
	\label{fig:notreg}
\end{figure}

Registering a collection of shapes presents challenges that extend well beyond pairwise alignment. Although pairwise registration methods can be applied independently across the collection, they do not necessarily capture the shared geometric structure of the shape space or ensure globally consistent correspondences. A fundamental limitation is path dependence: as demonstrated in \cite{boyer2011algorithms}, correspondences obtained independently between pairs of shapes may be inconsistent when composed along different paths through the collection. For example, registering shape $A$ directly to shape $B$ may yield a different correspondence than registering $A$ to $C$ and subsequently $C$ to $B$. Consequently, pairwise registrations do not necessarily establish a globally consistent coordinate system across the shape space. This phenomenon is illustrated in Figure~\ref{fig:notreg}, where landmarks propagated along different paths lead to distinct corresponding locations on $B$ and $B'$ (image adapted from \cite{boyer2011algorithms}).

\vspace{-1cm}

An alternative approach is to address registration at the level of the entire shape-space collection, exploiting the shared geometric structure to establish correspondences across multiple shapes \cite{gao2019gaussian, ravier2018eyes, styner2006framework, charon2013varifold, jin2021topology, anaya2026registration}. However, many existing methods restrict the correspondence to points that already exist in the given shapes. This imposes a fundamental limitation: registration accuracy is constrained by the initial discretization, even when more accurate correspondences exist between the underlying continuous shapes. Therefore, improving registration may require identifying and reconstructing corresponding locations beyond the original samples.

The challenge becomes more pronounced when the dataset consists of a collection of geometrically similar shapes with subtle morphological variations. Such data exhibit a two-level geometric structure: each surface possesses its own intrinsic geometry, while the collection is characterized by geometric relationships between the shapes. This hierarchical structure motivates the perspective of a ``manifold of manifolds,'' where the geometry of the shape space must be learned while accounting for the intrinsic geometry of its constituent shapes. 

In this work, we leverage both levels of geometry to construct a shared representation of the entire collection, enabling correspondences to be established and iteratively refined beyond independent pairwise registration. Our approach builds on Horizontal Diffusion Maps (HDM) \cite{gao2015hypoelliptic}, which incorporates both the geometry within individual shapes and the relationships between shapes through a fiber-bundle framework. We use the resulting horizontal representation to define a common coordinate system for the collection and introduce an iterative propagation procedure that generates new points on the shapes according to their shape-space correspondences. By repeatedly recomputing the shape-space representation as the shapes evolve, the method allows the correspondence and the underlying geometry to refine one another.

Our key contribution is a framework that combines global shape-space geometry with correspondence refinement beyond the initial sampling, enabling fine registration across an entire shape collection rather than relying on independent pairwise alignments. Specifically, our contributions are threefold: (1) A novel shape-space registration framework, \textit{Iterative Reweighted Shape Registration via Horizontal Random Walks (IRSR)}, that leverages the collective geometry of a shape collection to establish and iteratively refine correspondences. Unlike approaches restricted to the initial discretization, IRSR identifies and reconstructs new corresponding points, progressively improving registration across the collection. (2) A theoretical foundation establishing perturbation stability of the HDM spectral representation, locality and geometric-fidelity bounds for the propagation step, convergence of the iterative registration, and robustness under bounded perturbations. These results also provide theoretical insights applicable beyond the proposed registration framework. (3) Numerical validation on synthetic shapes with controlled geometric variations and anatomical surfaces motivated by evolutionary biology \cite{faigenbaum2023studying}, demonstrating progressive correspondence refinement and the construction of a common sampling across the shape collection.

\section{Background}

Shape registration is a fundamental problem in geometric data analysis, enabling the alignment, comparison, and establishment of correspondences between geometric objects. While two-dimensional surfaces embedded in three dimensions provide a prominent example, registration arises across a broad range of representations, including point clouds, curves, and anatomical structures. This section focuses on the mathematical and computational foundations relevant to registration across collections of shapes. We begin with representative methods for 3D point-cloud and surface registration, highlighting their limitations in shape-space settings. We then introduce classical Diffusion Maps \cite{coifman2005geometric} as a framework for recovering the intrinsic geometry of data, followed by the differential-geometric notion of fiber bundles, which provides a natural structure for collections of related shapes. Finally, we present the Horizontal Diffusion Maps (HDM) framework \cite{gao2021diffusion}, which  jointly capture the intrinsic geometry of individual shapes and the geometric relationships throughout the collection.

Classical 3D registration methods primarily address pairwise alignment. The foundational Iterative Closest Point (ICP) algorithm \cite{besl1992method} alternates between identifying nearest-neighbor correspondences and estimating a transformation that minimizes the alignment error. To improve robustness to initialization, noise, and partial overlap, feature-based approaches employ local geometric descriptors, such as Fast Point Feature Histograms (FPFH) \cite{rusu2009fast}, combined with robust matching techniques such as RANSAC \cite{fischler1981random} or 4PCS \cite{aiger20084}. Other methods, including the Normal Distributions Transform (NDT) \cite{biber2003normal}, represent local point-cloud geometry probabilistically and optimize alignment using distribution-based objectives. More recently, deep-learning-based approaches, including DCP \cite{wang2019deep}, Predator \cite{huang2021predator}, and GeoTransformer \cite{qin2022geometric}, have introduced learned geometric representations and correspondence estimation mechanisms based on neural architectures.

\textbf{Limitations in shape-space settings.} Despite their effectiveness in pairwise registration, these approaches do not directly address the additional geometric structure present in a collection of related shapes. In such settings, each shape possesses its own intrinsic geometry, while the collection exhibits geometric relationships that may provide valuable information for establishing correspondences. Registering shapes independently may overlook this shared structure and produce correspondences that are inconsistent across the collection. Furthermore, reliance on ambient Euclidean distances or local geometric features may fail to capture the intrinsic relationships needed for accurate correspondence, particularly when shapes exhibit nonrigid morphological variations. These challenges motivate a shift from independent pairwise alignment toward registration informed by the geometry of the entire shape space, while preserving the intrinsic structure of its constituent shapes.

\subsection{Learning shape-space geometry through diffusion}

 Classical Diffusion Maps (DM) \cite{coifman2006diffusion} provide a nonlinear framework to learn the intrinsic geometry of a data set from pairwise similarities, or, more explicitly, from a distance metric encoding the dissimilarity between data sample points. Given samples from an underlying manifold $\mathcal{M}$, a weighted graph defines a random walk on the data, whose infinitesimal limit is related to a diffusion process on $\mathcal{M}$. The resulting spectral representation provides intrinsic coordinates for the data by combining the eigenvalues and eigenvectors of the associated diffusion operator. In this way, diffusion-based methods replace the ambient representation of the data by coordinates adapted to its underlying geometry \cite{coifman2005geometric}.

However, when each data point is itself a geometric object, the data possess a richer, two-level structure. Each individual shape has its own internal geometry, while the collection of shapes is organized by relationships between the shapes. A natural mathematical setting for such data is therefore a \textit{shape space}, or more generally a space whose points are themselves geometric objects. In this setting, meaningful diffusion must account not only for distances between shapes, but also for the internal geometry of each shape and for the correspondences between them. To incorporate both within-shape and between-shape geometry, \textbf{Horizontal Diffusion Maps (HDM)} construct a diffusion process on the total space of the fiber bundle \cite{gao2021diffusion}.
For the definition of HDM we will need several definitions:

\begin{Definition}[Fiber Bundle]
A fiber bundle with base space $M$ and fiber space $F$ is a quadruple $(E,M,F,\pi)$, where $E$ is the total space and $\pi:E\rightarrow M$ is a smooth surjective map. For every $p\in M$, there exists an open neighborhood $U\subset M$ and a diffeomorphism
$$\phi:\pi^{-1}(U)\rightarrow U\times F$$
such that $\pi|_{\pi^{-1}(U)}=\pi_1\circ\phi$, where $\pi_1(u,f)=u$. The set $F_p=\pi^{-1}(\{p\})$
is the fiber over $p$.
\end{Definition}

In the present setting, the components of the fiber-bundle structure is the following:
\begin{enumerate}[nosep]
\item \textbf{Base space ($M$):} represents the space of shapes and the relationships between them.
\item \textbf{Fibers ($F_p$):} represent the individual geometric objects associated with points in the shape space, such as anatomical surfaces.
\item \textbf{Correspondence maps ($P_{yx}:F_x\rightarrow F_y$):} describe the correspondence between individual shapes and provide a mechanism for transporting geometric information between fibers.
\end{enumerate}

Let us now define the Continuous Procrustes (cP) distance between difference shapes as 

\begin{Definition} [Continuous Procrustes distance between surfaces (cP)] Given two surfaces $S_1$, and $S_2$, we
denote by
$\cA(S_1, S_2)$  the set of all area-preserving \cite{al2013continuous} diffeomorphisms, and let $\mathbb{E}_3$ be the Euclidean group on $\R^3$. Then the Continuous Procrustes distance between $S_1$ and $S_2$ is given as
\begin{equation}
\dcp(S_1,S_2)= \inf_{\C\in \A(S_1,S_2)} \,\left[\,
\inf_{R \in \mathbb{E}_3}\,\left(\, \int_{S_1} \, ||R(x)-\C (x) ||^2 \,d\vol_{S_1}(x) \, \right)^{1/2}
\, \right]\,.
\label{eq:cont_P_dist}
\end{equation}
\end{Definition}

cP provides one way to compare shapes by jointly measuring their geometric discrepancy and determining a point-to-point correspondence between them.

\textbf{Remark:} In many cases, the intrinsic
(but unknown) correspondence map between two shapes is {\em not} area-preserving. In the workflow proposed here, the cP correspondence is a first approximation only, used in constructing correspondence maps that typically will, in the end, not preserve areas. The definition of the cP correspondence map is a natural
continuous analog of a Procrustes procedure in which equal (reasonably large) numbers of sample points are chosen on each of $\cA{S_1,\,S_2}$, well-distributed on these surfaces in the sense that all the points have equal-area Voronoi regions, and then finding the best correspondence map between the two collections of $N$ points, so that neighbors are (if possible) mapped to neighbors.

We are now ready to define the HDM matrix. For a collection of $K$ shapes, with shape $S_\ell$ sampled at points ${x_{\ell,j}}$, the block of the HDM kernel connecting $x_{\ell,j}$ to $x_{k,i}$ is given by
\begin{equation}
\mathbf{W}_{\tau_1,\tau_2;j,\ell,i,k}= N_{j,\ell}
\exp\left(
-\frac{
|P_{k\ell}(x_{\ell,j})-x_{k,i}|^2+
|x_{\ell,j}-P_{\ell k}(x_{k,i})|^2
}{4\tau_1}
\right)
\exp\left(-\frac{D_{k,\ell}^2}{2\tau_2}\right),
\label{Diffusion_matrix}
\end{equation}
where $D_{k,\ell}$ denotes the cP distance between shapes $S_\ell$ and $S_k$, $P_{k\ell}$ denotes the correspondence map from $S_\ell$ to $S_k$, and $\tau_1,\tau_2$ control the diffusion scales associated with within-shape and between-shape geometry. The normalization factor $N_{j,\ell}$ ensures the appropriate normalization of the kernel.

The resulting operator admits a global spectral representation whose eigenvectors, $\Psi_r$, encode the geometry of the collection. Each eigenvector can be restricted to the points belonging to an individual shape, yielding a shape-specific representation while retaining information about the collection as a whole. For the $L$ leading eigenvectors, the local geometry of a shape $S_k$ can be represented through the weighted Gram matrix
\begin{equation}
\left(G_k^{\gamma}\right)_{\ell,\ell'}= \lambda_{\ell}^{\gamma/2}
\lambda_{\ell'}^{\gamma/2}
\langle\psi_{\ell,k},\psi_{\ell',k}\rangle ,
\label{G_points}
\end{equation}

where $\lambda_{\ell}$ is the eigenvalues of the HDM matrix.

The HBDD distance between two shapes can then be defined through a matrix distance between their corresponding representations, for example the Hilbert--Schmidt norm.

\begin{figure}[H]
 \centering
 \includegraphics[width=0.65\textwidth]{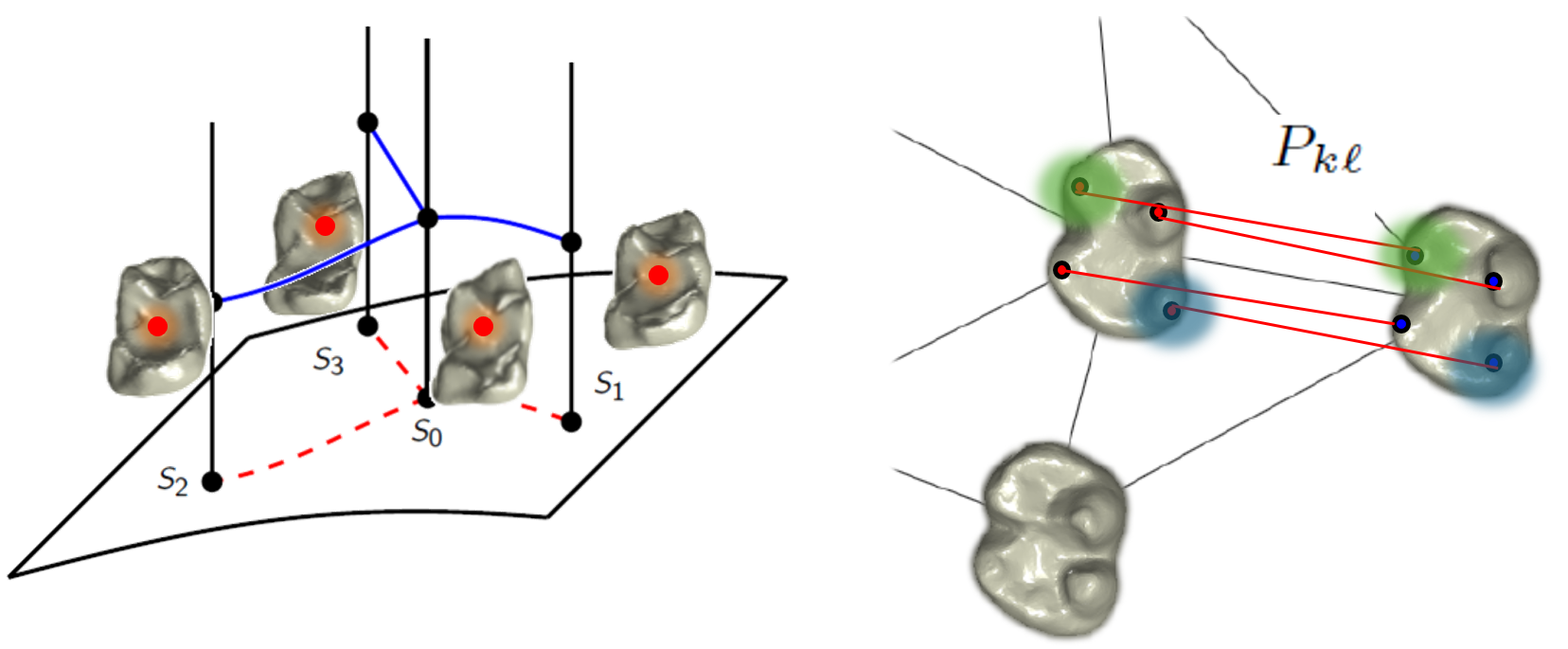} 
	\caption{\textbf{Fiber-bundle representation of a collection of shapes}. Left: Each anatomical surface (tooth) is represented as a point in the base shape space, with the corresponding shape forming its fiber. Right: Correspondence maps between fibers identify corresponding neighborhoods, whose geometric relationships are incorporated into the Horizontal Diffusion Maps construction.}.
	\label{fig:fiberbundle}
\end{figure}

Figure~\ref{fig:fiberbundle} illustrates the fiber-bundle construction using a collection of anatomical surfaces as an example. Each surface is represented by a point in the base shape space, while the surface itself constitutes the corresponding fiber. Thus, the base captures relationships between shapes, whereas each fiber retains the internal geometry of an individual shape. The correspondence maps between fibers provide a mechanism for relating points across different shapes. As illustrated on the right, a neighborhood around a point on one surface is mapped to the corresponding neighborhood on another surface. These correspondences allow the HDM construction to incorporate both the geometry within each surface and the relationships between surfaces.

This construction provides a common spectral representation in which the geometry of individual shapes and the relationships among shapes are encoded simultaneously. It therefore offers a natural foundation for registration across a collection: rather than establishing correspondence independently for each pair, points can be compared and propagated within a common shape-space representation.

\vspace{-1cm}
\vspace{-0.5cm}

\section{Iteratively re-weighted shape registration}

\label{sec:IRSRmethod}
{{The}}
Horizontal Diffusion Maps \cite{gao2021diffusion} 
{{described above}} provide a global representation of a collection of shapes by incorporating both the geometry of the individual shapes and the relationships between them. This representation provides a common shape-space coordinate system in which corresponding geometric structures can be identified across the collection. The present work builds on this representation to introduce \textit{Iterative Reweighted Shape Registration via Horizontal Random Walks (IRSR)}. A central motivation for IRSR is that existing registration methods typically operate on a fixed discretization of the shapes. Even when an accurate correspondence is obtained among the sampled points, the discretization itself may prevent the correspondence from being optimal for the underlying continuous shapes. IRSR addresses this limitation by using the HDM representation to identify corresponding locations and then generating new sample points through a weighted pull-back to the original shapes. The representation is recomputed after each update, allowing the shape-space geometry and the correspondence to be refined jointly.

Let $ \mathcal{S}=\{S_i\}_{i=1}^{K}$ denote a collection of discrete shapes, where $S_i=\{x_{i,j}\}_{j=1}^{N_i} \subset M_i \subset\mathbb{R}^3.$, where the \(M_i\) is the continuous physical surface from where the shape points were sampled. The formulation applies more generally to geometric objects embedded in other ambient spaces; shapes are used here as the primary application. Let  $P_{k\ell}$ denote the initial correspondence maps providing an approximation of the correspondence between pairs of shapes {{that}} are used to construct the initial HDM representation. Without loss of generality, $S_1$ is designated as the reference shape. The goal is to propagate $S_1$ points to the remaining shapes, producing registered point sets $\widehat S_i=\{\widehat x_{i,j}\}_{j=1}^{N_1}.$ 

\begin{figure}[H]
\centering
\captionsetup[subfloat]{farskip=0pt,captionskip=0pt,
aboveskip=0pt}
\subfloat[][]{
\includegraphics[width=0.8\textwidth]
{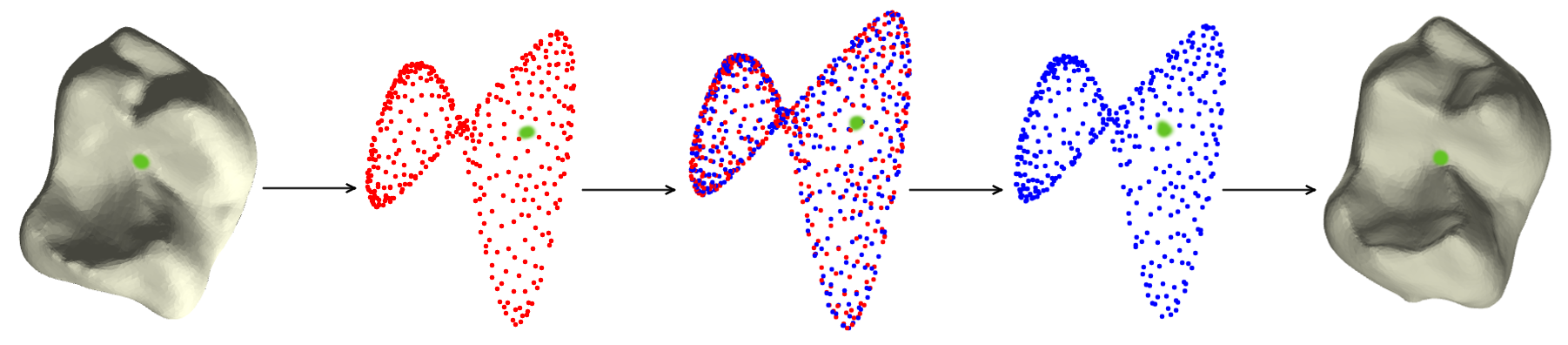}}

\subfloat[][]{
\includegraphics[width=0.45\textwidth]
{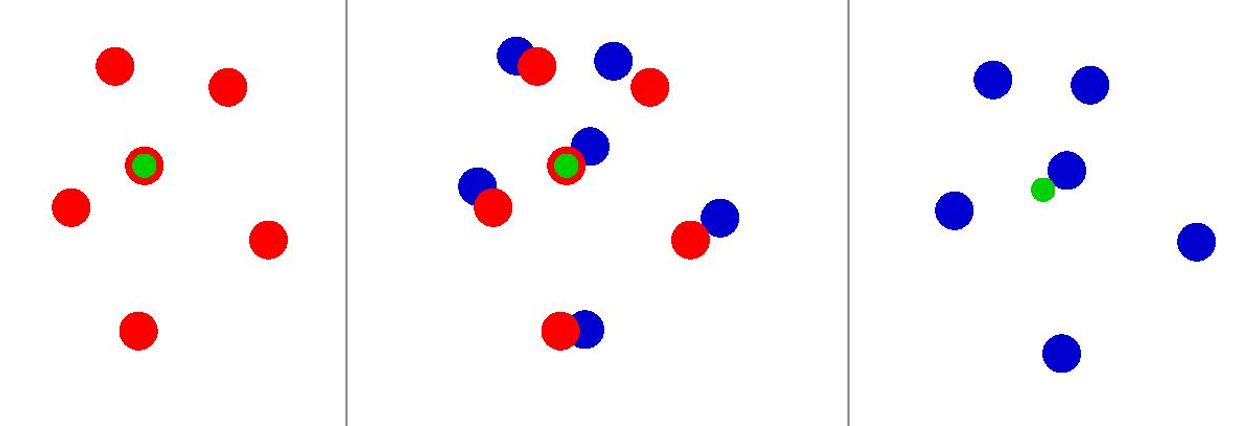}}

\caption{\textbf{Overview of shape-space construction and point propagation.} (A) The original shapes are mapped into a common spectral representation, in which corresponding geometric structures can be identified. Points
from the reference shape are then propagated through this representation and pulled back onto the individual shapes. (B) A schematic illustration of the local point propagation mechanism. The green reference point coincides with an existing sample on the red embedded shape but falls between samples on the blue embedded shape,
highlighting the need for interpolation to establish correspondence beyond the original sampling.}
\label{fig:propagate}
\end{figure}

\textbf{Step 1: Construction of the shape-space representation.}
At iteration $k$, the HDM matrix $\mathbf W^{(k)}$ is constructed according to Equation~\eqref{Diffusion_matrix}, using the current collection of  shapes. Its spectral decomposition provides eigenvalues $\lambda_\ell^{(k)}$ and eigenvectors $\Psi_\ell^{(k)}$. After removing the trivial eigenvector, the leading eigenvectors define a common spectral representation of the collection. For each shape $S_i^{(k)}$, this representation gives an embedded point set $ G_i^{(k)} =\{p_{i,j}^{(k)}\}_{j=1}^{N_i},$ thus providing a common coordinate system in which geometric structures across the shapes can be compared and propagated, as illustrated in Figure~\ref{fig:propagate}.

\vspace{-1cm}

For the analysis below, it is useful to denote the embedding at iteration $k$ by
\begin{equation}
\Phi^{(k)}(x) := G^{(k)}(x) =  \operatorname{diag} (\sqrt{\lambda_2^{(k)}},\ldots,\sqrt{\lambda_L^{(k)}}) \bar\Psi^{(k)}(x),
\label{eq:Phi}
\end{equation}
where $\bar\Psi^{(k)}$ denotes the appropriately normalized eigenvector representation; note that we truncate the spectral representation, limiting it to the the first $L$ eigenvectors.

\textbf{Step 2: Local resampling in shape space.}

Recall that \(M_i\subset\mathbb R^3\) is the original continuous physical surface, from which  \(S_i^{(k)}\subset M_i\) were discrete sampling. In a parallel way, we define \(\mathcal G_i^{(k)}\subset\mathbb R^d\) as the continues surface constructed from points in \(G_i^{(k)}\). Noteworthy that \(M_i\) remains fixed throughout the algorithm, whereas \(S_i^{(k)}\) changes at every iteration. Also, while the points embedded version $G_i^{(k)}$ are different in each iterations, we are not deforming the embedded surface $\mathcal G_i^{(k)}$ but selecting new points on it. If a continuous extension of \(\Phi^{(k)}\) exists, we can potentially write $\mathcal G_i^{(k)}\approx\Phi^{(k)}(M_i).$

\begin{figure}[H]
\centering
\includegraphics[width=0.5\textwidth]{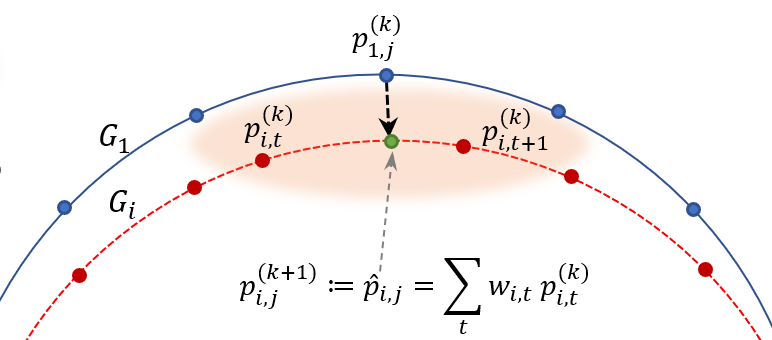}
\caption{\textbf{Point projection and local representation in shape space.}
A point from the reference representation is projected onto the corresponding embedded shape and represented as a weighted combination of nearby points. The same weights are subsequently used to construct a new point on the original shape.}
\label{fig:projection}
\end{figure}

For each reference point $p_{1,j}^{(k)}\in G_1^{(k)}$, its corresponding location on $G_i^{(k)}$ is determined by projection in the common shape-space representation:
\begin{equation}
\widehat p_{i,j}^{(k)} := \operatorname{argmin}_{p\in \mathcal G_i^{(k)}}
|p-p_{1,j}^{(k)}|_2.
\label{eq:proj_in_template_space}
\end{equation}
Since we seek points on $\mathcal G_i^{(k)}$, the newly generated points need not belong to $G_i^{(k)}$. Each projected point is then represented as a weighted combination of nearby points in $G_i^{(k)}$:
\begin{equation}
\widehat p_{i,j}^{(k)}=\sum_{t=1}^{N_i} w_{i,j,t}^{(k)} p_{i,t}  =\sum_{t=1}^{N_i} w_{i,j,t}^{(k)} \Phi^{(k)}(x_{i,t}^{(k)}),
\label{eq:New_points_in_TS2}
\end{equation}
where $w_{i,j,t}^{(k)}\geq0,
\text{ }
\sum_{t=1}^{N_i}w_{i,j,t}^{(k)}=1.$ The weights are locally supported, so that only points in a neighborhood of the projected location contribute. Their specific construction, including Gaussian and barycentric choices, is discussed in Section~\ref{sec:Weights_Selection}. For an illustration of the projection process in the template space see Figure~\ref{fig:projection}).

\vspace{-1.5cm}

\textbf{Step 3: Weighted pull-back and iterative refinement.}
The weights determined in the shape-space representation are transferred back to the original shapes. The corresponding point on $S_i^{(k)}$ is defined by
\begin{equation}
\widehat x_{i,j}^{(k+1)} = \sum_{t=1}^{N_i}
w_{i,j,t}^{(k)}x_{i,t}^{(k)},
\label{eq:Iterative_update}
\end{equation}
Although all contributing points belong to \(M_i\), their weighted average does not necessarily belong to \(M_i\), because the surface is generally not convex. We therefore define the closest-point projection $\Pi_{M_i}(z)
=
\arg\min_{y\in M_i}\|y-z\|_2^2,
$ and define 
\[
x_{i,j}^{(k+1)}
=
\Pi_{M_i}(\widehat x_{i,j}^{(k+1)}).
\]
In this way, we preserve the underlying geometry of the registration algorithm. Thus, the shape-space correspondence determines a new sampling of the original geometric object. In particular, the procedure is not restricted to the initial set of sampled points. The updated shapes are then used to construct a new HDM representation, and the projection and pull-back steps are repeated, resulting in a
feedback procedure, looping from shapes to HDM representation, then to the new correspondences, and back to the updated shapes. The iteration terminates when the aggregate displacement between successive configurations falls below a prescribed tolerance. The complete procedure is summarized in Algorithm~\ref{alg:Alg1_}.

Notably, at each iteration \(k\), the HDM matrix \(H^{(k)}\), its eigendecomposition \(\{\lambda_\ell^{(k)},\Psi_\ell^{(k)}\}\), and the resulting embedding \(\Phi^{(k)}\) are recomputed from the updated shapes and then used to determine the new correspondences and weights. This evolving representation introduces an important theoretical challenge, addressed in Section~\ref{sec:mainResults}: establishing the stability of the HDM spectral representation as the underlying shapes are iteratively perturbed.

\begin{algorithm} [H]
	\caption{Fine shape registration via iterative horizontal random walk (IRSR)}
	\label{alg:Alg1_}
	\begin{algorithmic}[1]
		\State {\bfseries Input:} $\{S_i\}_{i=1}^{K}$ where  $S_i = \{x_{i,j}\}_{j=1}^{N_i}$,  initial correspondence maps $P_{k,\ell}$, tolerance $\epsilon$
		\State{\bfseries Output:} registered shapes $\hat S_i = \{\hat x_{i,j}\}_{j=1}^{N_{1}}$
        \State {Initialize $S_i^{(0)} = S_i$}
        \Repeat
		\State {Calculate the  HDM matrix $\mathbf{W^{(k)}}$ for $S_i^{(k)}$ using \eqref{Diffusion_matrix}.}
		\State {Compute the leading eigenvalues $\lambda_\ell^{(k)}$ and eigenvectors $\Psi_\ell^{(k)}$ of $\mathbf{W^{(k)}}$.}
            \State {Construct the HDM representation $G_i^{(k)} =  \{p_{i,j}^{(k)}\}_{j=1}^{N_i}$.}

		\For {each shape $G_i^{(k)}$, where $i>1$}
                \For {each point $p_{1,j}^{(k)} \in G_{1}^{(k)}$}
        	\State Project $p_{1,j}^{(k)}$ onto $G_i^{(k)}$, obtaining $\widehat p_{i,j}^{(k)}$
            \State Determine normalized local weights $w_{i,j,t}^{(k)}$
                \State{\textbf{Weighted Pull-back}: $ \widehat x_{i, j} ^{(k+1)} = \sum_t w_{i, j, t} x_{i,t}^{(k)} $, and $x_{i,j}^{(k+1)} =\Pi_{M_i}(\widehat x_{i,j}^{(k+1)})$.}
                
            \EndFor
	\EndFor
 
	\Until{$\sum_i \|S_i^{(k+1)} - S_i^{(k)}\|_F<\epsilon$}
        \State {Set $\hat S_i = S_i^{(k+1)}$.}
	\end{algorithmic}

\end{algorithm}

\vspace{-1cm}

Here $S_1$ remains fixed throughout the procedure and serves as the reference shape. Even though the numbers of samples $N_i$ may differ across shapes, each iteration produces $N_1$ points on every registered shape because the sampling of the reference shape is propagated to the remaining shapes. The projection in the embedded representation is assumed to be unique, and the weights satisfy $ \sum_t w_{i,j,t}^{(k)}=1. $ The shape-space geometry is determined by the HDM construction, while the underlying geometric distance between shapes is measured using the continuous Procrustes distance.

\paragraph{From geometry learning to geometric refinement: links to LLE and IRLS.}
The local weighted reconstruction in IRSR is conceptually related to Locally Linear Embedding (LLE) \cite{saul2000introduct}, but the roles of the two spaces are reversed: rather than using local weights to construct a low-dimensional representation, IRSR determines local weights in the shape-space representation and transfers them back to the original geometry. The iterative reweighting is also reminiscent of Iteratively Re-weighted Least Squares (IRLS) \cite{daubechies2010iteratively}, although here the weights update the spatial sampling of the shapes rather than the coefficients of an inverse problem. In this sense, IRSR brings together the strengths of both approaches, combining the geometric learning principles of LLE with the adaptive reweighting strategy of IRLS to progressively learn and refine the shape-space geometry throughout the registration process.

\subsection{Weight selection}
\label{sec:Weights_Selection}

Let $\hat p_{i,j}$ denote the projected point obtained in \eqref{eq:proj_in_template_space}. We now consider different strategies for representing $\hat p_{i,j}$ as a weighted combination of its neighboring points, as in \eqref{eq:New_points_in_TS2}. Importantly, all weights are computed in the template space, after embedding the data using HDM. We consider several weighting schemes and discuss their respective advantages and limitations for the IRSR framework. Their performance is compared numerically on a dataset in Section~\ref{sec:Numerical_Examples}. We begin with the simplest approach.

\subsubsection{Barycentric coordinates}

Barycentric coordinates represent a point with respect to a given simplex. If $\{p_k\}_{k=0}^{n}$ are affinely independent points in an $n$-dimensional Euclidean space, any point $q$ in their affine span can be written as $
q=\sum_{k=0}^{n} t_k p_k, \text{ } \sum_{k=0}^{n}t_k=1.$ In our setting, for a point $\hat p_{i,j}\in\mathbb{R}^3$, we identify its three nearest neighbors, $p_{i,j_1}$, $p_{i,j_2}$, and $p_{i,j_3}$, and compute the barycentric coordinates of $\hat p_{i,j}$ with respect to the triangle formed by these points. The resulting coefficients are used as the interpolation weights.

\subsubsection{Gaussian weights}

A more flexible alternative is to assign weights according to the distance from the projected point. For each source point $p_{i,t}$, define the unnormalized weight
\begin{equation}
\label{eq:w}
\widetilde w_{i,j,t} = \exp\left( -\frac{\|\hat p_{i,j}-p_{i,t}\|^2}{h^2} \right),
\end{equation}

where $i$ denotes the shape index, $j$ denotes the target point being updated, and $t$ denotes a source point contributing to the update, and $h>0$ controls the spatial scale of the weighting. The weights are then normalized so that
$ w_{i,j,t}\geq 0, \text{ } \sum_{t=1}^{N_i}w_{i,j,t}=1.$

For the theoretical analysis, we use the truncated Gaussian kernel
\begin{equation}
\label{eq:tranc_w}
K_h(r) = \exp\left(-\frac{r^2}{h^2}\right) \mathbf{1}_{\{r\leq\delta\}},
\end{equation}

which restricts the update to a local neighborhood of radius $\delta$.

\subsubsection{Curvature-aware weight selection}

We also consider a curvature-aware extension that incorporates local surface geometry into the weighting scheme. Points with similar local curvature are assigned higher affinity, with the aim of better preserving prominent geometric features such as ridges and valleys. Local curvature is estimated using the Dirichlet Normal Energy (AriaDNE) method \cite{shan2019ariadne}. The resulting scalar curvature descriptor is normalized and appended to the embedded coordinates, yielding an augmented representation $\bar p_{i,j}\in\mathbb{R}^{L+1}$. The weights are then computed from distances in this augmented space.

\subsubsection{Denoised manifold-based weights}

The finite sampling of the HDM representation may introduce discretization effects and local fluctuations around the underlying continuous template manifold. To reduce the influence of these perturbations on the interpolation step, we also consider a manifold-based weighting scheme using the Manifold Locally Optimal Projection (MLOP) method \cite{faigenbaum2023manifold}. The aggregated point set $ \bigcup_{i=1}^{K}G_i $ is treated as a noisy sampling of an underlying manifold $\mathcal{M}$, from which a denoised approximation $\widehat{\mathcal{M}}$ is reconstructed. Let $\pi_{\widehat{\mathcal{M}}}:\mathbb{R}^{L}\rightarrow\widehat{\mathcal{M}}
$ denote the corresponding projection, and define $\bar p_{i,j}=\pi_{\widehat{\mathcal{M}}}(p_{i,j}).$

The weights are then computed using distances on the denoised manifold, for example,
$$ w_{i,j,t} = \frac{ \exp\left( -d_{\widehat{\mathcal{M}}}(\bar p_{1,j},\bar p_{i,t})^2/h^2 \right)}{ \displaystyle
\sum_{r=1}^{N_i} \exp\left( -d_{\widehat{\mathcal{M}}}(\bar p_{1,j},\bar p_{i,r})^2/h^2 \right) }, \label{eq:mlop_weights}
$$

where $d_{\widehat{\mathcal{M}}}$ denotes the intrinsic distance on $\widehat{\mathcal{M}}$. This construction aims to make the resampling step less sensitive to finite-sample fluctuations in the HDM embedding while retaining the underlying manifold geometry. 

\section{Main results}
\label{sec:mainResults}
Our algorithm is an iterative process during which the embedding itself, depending on the point locations on each of the shapes, changes at each iteration. This makes the convergence analysis highly non trivial. Our analysis is based on a sequence of stability and descent properties that together establish the well-posedness of the iterative registration procedure. First, we show that small changes in the point-cloud coordinates induce small changes in the HDM matrix and, provided a uniform spectral gap is maintained, small changes as well in the corresponding spectral subspaces. The smoothness of the spectral coordinate map then allows the weighted physical update to be related, up to a second-order error, to the corresponding update in the spectral embedding space. Finally, the HBDD discrepancy to the fixed template is shown to be non-increasing under the registration step. Together, these properties provide the stability of the spectral representation and the descent of the registration energy required for the convergence result stated below.

We wish to stress here that some of the lemmas we use in our proofs may be applicable to other settings of HDM, and are not limited to the registration. Especially the robustness analysis to small perturbations. The main contribution of our article is described formally in the following theorem.

\begin{Theorem}[Convergence of the IRSR algorithm]
\label{thm:IRSR_convergence}
Let $\mathcal{S}^{(k)} = \{S_1^{(k)},\ldots,S_K^{(k)}\} $ be the sequence of shape configurations generated by Algorithm~\ref{alg:Alg1_}, and without loss of generality let $S_{1}$ be fixed, later refereed to as the template. Let us assume that the iterates $\mathcal S^{(k)}$ remain in a compact neighborhood of a smooth manifold $M$,  that the projection maps and continuous procrustes distance are locally Lipschitz in this neighborhood,  that the spectral coordinate maps $\Phi^{(k)}$ are uniformly $C^2$, and that, for some $\alpha_0 > 0$,  the spectral gap satisfies $ \lambda_L^{(k)}-\lambda_{L+1}^{(k)} \ge \alpha_0 
\text{ for all }k,
$  where $\lambda_L^{(k)}$ is the largest eigenvalue of 
$\mathbf{W}^{(k)}$.

Assume additionally that the pull-back weights are nonnegative, normalized, and locally supported, and that the projection--pull-back step is non-expansive with respect to the HBDD discrepancy. Define the aggregate HBDD energy by
$ \mathcal{E}(\mathcal{S}^{(k)}) = \sum_{i=1}^K d_{\mathrm{HBDD}} \bigl(S_{1},S_i^{(k)}\bigr)^2. $ Then 
\newline 
(A) the sequence ${\mathcal{E}(\mathcal{S}^{(k)})}_{k\geq0}$ is non-increasing and converges.\newline
(B) Moreover, every accumulation point of the sequence ${\mathcal{S}^{(k)}}$ is a stationary point of $\mathcal{E}$.\newline (C) In addition, the spectral embedding remains stable throughout the iteration:
$$ \operatorname{dist} \bigl( \Psi^{(k+1)},\Psi^{(k)} \bigr) \leq \frac{L_W}{\alpha_0} \left\| \mathcal{S}^{(k+1)}-\mathcal{S}^{(k)} \right\|_F. $$
where $L_W>0$ is the Lipschitz constant. Thus, as long as the spectral gap remains bounded away from zero, the iterative registration process does not produce discontinuous changes in the spectral coordinate system.
\end{Theorem}

The general flow of the lemmas proved below, which establish this theorem, is as follows: (a) local pull-back; (b) small physical perturbation; (c) small HDM perturbation; (d) small spectral perturbation; (e) HBDD descent; (f) convergence. We bound the spectral drift by the physical shape displacement and ensure that the iterative alignment process converges toward a globally consistent coordinate system without the risk of discontinuous spectral jumps. The weighted pull-back is not merely a weighted averaging operation; because the weights are nonnegative and normalized, it is a convex-combination operator. Consequently, every updated point remains  within the convex hull of the points used in its update. This provides a basic stability property: the physical update cannot introduce arbitrarily large excursions or increase the diameter of the point set.

\textbf{Note: } {\em Consistent choice of eigenbasis}. The eigenvectors defining the HDM embedding are not uniquely determined: individual eigenvectors are defined up to sign, while eigenvectors associated with eigenvalues with multplicity grater than 1 may undergo an arbitrary orthogonal change of basis. To remove this ambiguity across consecutive iterations, we choose the eigenbasis at each iteration to be maximally aligned with that of the preceding iteration. Specifically, if \(U^{(r)}=[\psi_1^{(r)},\ldots,\psi_k^{(r)}]\) and \(U^{(r+1)}=[\psi_1^{(r+1)},\ldots,\psi_k^{(r+1)}]\), we replace \(U^{(r+1)}\) by \(U^{(r+1)}Q_r\), where
$$ Q_r=\arg\min_{Q\in O(k)}\|U^{(r+1)}Q-U^{(r)}\|_F .$$

This orthogonal Procrustes alignment fixes a consistent representative of the spectral subspace at each iteration (and reduces to a consistent sign choice for simple eigenvalues). In what follows, the HDM eigenbasis, and hence the embedding \(\Phi^{(r)}\), is understood to be chosen according to this convention.

\subsection{Locality and geometric fidelity of the update}

Let us first notice that since the physical update is a convex combination of the current fiber points, the updated points remain within the convex hull of the preceding iterate. While this guarantees boundedness, repeated convex averaging may induce geometric shrinkage, motivating projection onto the original surface. Thus, given our pull-back construction, a natural statement is that each resampled point remains close to the underlying shape \(S_i\), with an error controlled by the locality radius \(\delta\) and the sampling/discretization error.

\begin{Lemma}[Local update displacement bound]
\label{Lemma:closeX}
Let the physical update at iteration $k$ be given by (\ref{eq:Iterative_update}), with non-negative weights 
normalized to 1. 
Then the displacement of each updated point is bounded by the largest physical distance between $x_{i,j}^{(k)}$ and any point
receiving positive weight: 
\[ \left\|  x_{i,j}^{(k+1)}-x_{i,j}^{(k)} \right\| \leq \max_{\{t:\,w_{i,j,t}^{(k)}>0\}} \left\| x_{i,t}^{(k)}-x_{i,j}^{(k)}
\right\|.\]
In particular, the following two choices of weights provide explicit local displacement bounds.

\begin{enumerate}

\item[\rm (A)] \textbf{Truncated gaussian weights.} Defined in (\ref{eq:tranc_w}) with $r \le \delta$, with $\delta>0$. Suppose further that, in the relevant local neighborhood, the physical and HDM distances satisfy
\[ \left\| x_{i,t}^{(k)}-x_{i,j}^{(k)} \right\| \leq C_{\mathrm{HDM}}\, d_{\widehat{\mathcal M}} \left(p_{1,j}^{(k)},p_{i,t}^{(k)}\right) \]
for some constant $C_{\mathrm{HDM}}>0$. Then,  $ \left\| x_{i,j}^{(k+1)}-x_{i,j}^{(k)} \right\| \leq  \delta C_{\mathrm{HDM}}.$

\item[\rm (B)] \textbf{Barycentric weights.}
Suppose that the weights $w_{i,j,t}^{(k)}$ are barycentric coordinates associated with a local simplex containing the point
$x_{i,j}^{(k)}$, and that every vertex of this simplex satisfies $ \left\| x_{i,t}^{(k)}-x_{i,j}^{(k)} \right\| \leq L_{\max} $, whenever $w_{i,j,t}^{(k)}>0$. Then $\left\| x_{i,j}^{(k+1)}-x_{i,j}^{(k)} \right\| \leq L_{\max}.$
\end{enumerate}
\end{Lemma}

\begin{proof}
From the definition of the physical update,
\[ x_{i,j}^{(k+1)}-x_{i,j}^{(k)} = \sum_{t=1}^{N_i} w_{i,j,t}^{(k)} \left( x_{i,t}^{(k)}-x_{i,j}^{(k)}
\right). \]
Therefore, by the triangle inequality,
\[ \begin{aligned} &
\left\| x_{i,j}^{(k+1)}-x_{i,j}^{(k)} \right\| \leq \sum_{t=1}^{N_i} w_{i,j,t}^{(k)} \left\| x_{i,t}^{(k)}-x_{i,j}^{(k)} \right\|\leq \left( \max_{\{t:\,w_{i,j,t}^{(k)}>0\}} \left\| x_{i,t}^{(k)}-x_{i,j}^{(k)}
\right\| \right) \sum_{t=1}^{N_i}w_{i,j,t}^{(k)}= 
\\& =\max_{\{t:\,w_{i,j,t}^{(k)}>0\}} \left\| x_{i,t}^{(k)}-x_{i,j}^{(k)} \right\|.
\end{aligned}
\]
This proves the general displacement bound.

For case \rm (A), the truncation condition implies that $w_{i,j,t}^{(k)}>0 \quad\Longrightarrow\quad d_{\widehat{\mathcal M}} \left(p_{1,j}^{(k)},p_{i,t}^{(k)}\right) \leq\delta.$ By the assumed local comparison between the HDM and physical distances, $\left\| x_{i,t}^{(k)}-x_{i,j}^{(k)} \right\| \leq \delta C_{\mathrm{HDM}}$, for every $t$ with $w_{i,j,t}^{(k)}>0$. Hence, what we have is $\left\| x_{i,j}^{(k+1)}-x_{i,j}^{(k)} \right\| \leq \delta C_{\mathrm{HDM}}.$

For case \rm (B), every point receiving positive weight is a vertex of the local simplex and satisfies that $ \left\| x_{i,t}^{(k)}-x_{i,j}^{(k)} \right\| \leq L_{\max}.$  Therefore, the general bound gives $ \left\| x_{i,j}^{(k+1)}-x_{i,j}^{(k)} \right\| \leq L_{\max}, $ which completes the proof.
\end{proof}

\subsection{Stability of the HDM shape-space representation}

Note that the eigenvector matrix $\Psi^{(k)}$ and therefore  the embedding $\Phi^{(k)}$   are both defined strictly for the sample points  $x_{i,j}^{(k)}$ at iteration $k$; however,  we need to analyze the spectral behavior at the updated points $x_{i,j}^{(k+1)}$. We will prove now that the updated coordinate map can be viewed as a first-order approximation of the optimal spectral update, by 
relying on Lemma \ref{Lemma:closeX} and evaluating the local Taylor expansion. Thus the physical weighted pull-back provides a first-order approximation to the corresponding spectral update.

\begin{Lemma}[Linearization of the spectral update] \label{Lemma:linearization} Let $\Phi^{(k)}$ denote the spectral coordinate map constructed at iteration step $k$ (that is, the actual HBDD embedding, including the factors $\sqrt{\lambda^{(k)}_{\ell}}$, defined in (\ref{eq:Phi}) ). Assume that $\Phi^{(k)}$ is twice continuously differentiable in a neighborhood of $x_{i,j}^{(k)}$. Let $x_{i,j}^{(k+1)} $ be defined as in (\ref{eq:Iterative_update})  with positive and normalized weights. Then 
\begin{equation}
\Phi^{(k)}(x_{i,j}^{(k+1)}) = \sum_{t=1}^{N_i} w_{i,j,t}^{(k)} \Phi^{(k)}(x_{i,t}^{(k)}) + \mathcal{R}_{i,j}^{(k)}
\end{equation}
where the remainder satisfies $\|\mathcal{R}_{i,j}^{(k)}\|=O(\delta^2) $ whenever the weights are supported in a $\delta$-neighborhood of $x_{i,j}^{(k)}$. In particular, for the truncated Gaussian weights of Lemma~\ref{Lemma:closeX}, \[ \Phi^{(k)}(x_{i,j}^{(k+1)}) = \widehat{p}_{i,j}^{(k)} + O(\delta^2), \] where $\widehat{p}_{i,j}^{(k)}$ are defined as in equation \ref{eq:New_points_in_TS2}.

\end{Lemma} 

\begin{proof} For simplicity, we omit the iteration 
subscript in the following argument, and drop other indices as well, writing, 
$ x_j=x_{i,j}^{(k)},\text{ } x_t=x_{i,t}^{(k)},\text{ } w_t=w_{i,j,t}^{(k)},\text{ } \Psi=\Phi^{(k)}. $ By Taylor expansion around $x_j$, 
\begin{equation}
    \Phi(x_t) = \Phi(x_j) + \mathbf{J}_{\Phi}(x_j)(x_t-x_j) + R_t
    \label{eq:pse_taylor}
\end{equation}

where $\|R_t\| \leq C\|x_t-x_j\|^2 $ for some constant $C$ in the relevant neighborhood. 
Taking the weighted sum of equation (\ref{eq:pse_taylor}) gives
\[ \begin{aligned} 
\sum_t w_t\Phi(x_t) &= \Phi(x_j) + \mathbf{J}_{\Phi}(x_j) \sum_t w_t(x_t-x_j) + \sum_t w_tR_t \\&= \Phi(x_j) + \mathbf{J}_{\Phi}(x_j) \left( x_{i,j}^{(k+1)}-x_{i,j}^{(k)} \right) + \sum_t w_tR_t.
\end{aligned} \] 

where the last equality follows since $ \sum_t w_t(x_t-x_j) = x_{i,j}^{(k+1)}-x_{i,j}^{(k)}.$

On the other hand, the Taylor expansion of \(\Phi\) around \(x_j\), evaluated at \(x_{i,j}^{(k+1)}\) , gives 
\[ \Phi(x_{i,j}^{(k+1)}) = \Phi(x_j) + \mathbf{J}_{\Phi}(x_j) \left( x_{i,j}^{(k+1)}-x_{i,j}^{(k)} \right) + R_{i,j}^{(k)}, \] where \[ \|R_{i,j}^{(k)}\| \leq C \left\| x_{i,j}^{(k+1)}-x_{i,j}^{(k)} \right\|^2. \] 

Comparing the two expressions, we obtain \[ \Phi(x_{i,j}^{(k+1)}) = \sum_t w_t\Phi(x_t) + \mathcal{R}_{i,j}^{(k)}, \] where $\mathcal{R}_{i,j}^{(k)} = R_{i,j}^{(k)} - \sum_t w_tR_t. $ Since the weights are supported in a $\delta$-neighborhood, $ \|x_t-x_j\|\leq\delta, $ and by Lemma~\ref{Lemma:closeX}, $ \left\| x_{i,j}^{(k+1)}-x_{i,j}^{(k)} \right\| =O(\delta). $ Consequently, \[ \|R_{i,j}^{(k)}\|=O(\delta^2), \qquad \left\|\sum_t w_tR_t\right\|=O(\delta^2), \] and therefore $ \|\mathcal{R}_{i,j}^{(k)}\|=O(\delta^2). $  
\end{proof}

The algorithm starts by computing $\mathbf{W}^{(k)}$ from $S^{(k)}$. For the algorithm to converge, the map from the coordinates to the embedding must be stable. First, we establish that small perturbations of the point-cloud configuration lead to small perturbations of the HDM matrix. We then use this stability to establish the stability of the associated spectral embedding.

\begin{Lemma}[Stability of the HDM construction under shape perturbations] \label{lemma:W_Lipschitz} 

Let $\mathbf{W}(S)$ denote the HDM matrix constructed from a configuration of point clouds $ S=\{S_1,\ldots,S_M\}. $ Assume that the point configurations remain in a sufficiently small neighborhood in which the projection maps $P_{k\ell}$ and the cP distance are locally Lipschitz. Then the mapping  $ S\longmapsto \mathbf{W}(S) $ is locally Lipschitz. In particular, there exists a constant $L_W>0$, depending on the bandwidths and the local shape geometry, such that
the Frobenius norm of the difference $\mathbf{W}^{(k+1)}-\mathbf{W}^{(k)}$ satisfies
\[ \left\| \mathbf{W}^{(k+1)}-\mathbf{W}^{(k)} \right\|_F \leq L_W \left\| S^{(k+1)}-S^{(k)} \right\|_F. \] \end{Lemma} 

\begin{proof} Each entry in $\mathbf{W}$ is of the form defined in equation \ref{Diffusion_matrix}. The functions appearing in this expression are smooth with respect to their arguments. In particular, the Gaussian function is smooth and globally Lipschitz on bounded sets, while the Euclidean norm, the projection maps, and the cP distance are locally Lipschitz in the neighborhood under consideration. Consequently, each entry $W_{j,\ell,i,k}$ is a function that is locally Lipschitz 
with respect to the the coordinates of the points in the data clouds. Therefore, for every entry there exists a constant $L_{j,\ell,i,k}$ such that
\[ \left| W_{j,\ell,i,k}^{(k+1)} - W_{j,\ell,i,k}^{(k)} \right| \leq L_{j,\ell,i,k} \left\| S^{(k+1)}-S^{(k)} \right\|_F. \] 
Since the number of entries is finite and the point configurations remain in a bounded neighborhood, the constants can be uniformly bounded by some $L_0>0$. Hence, 
\[ \begin{aligned} \left\| \mathbf{W}^{(k+1)}-\mathbf{W}^{(k)} \right\|_F^2 &= \sum_{j,\ell,i,k} \left| W_{j,\ell,i,k}^{(k+1)} - W_{j,\ell,i,k}^{(k)} \right|^2\leq C \left\| S^{(k+1)}-S^{(k)} \right\|_F^2, \end{aligned} \] 
for some constant $C>0$. Taking square roots gives $\left\| \mathbf{W}^{(k+1)}-\mathbf{W}^{(k)} \right\|_F \leq L_W \left\| S^{(k+1)}-S^{(k)} \right\|_F. $ This proves the result. \end{proof}

We are now ready to state the core stability result of the IRSR algorithm. The lemma shows that the stability of the spectral embedding is governed by the spectral gap of the HDM matrix. A larger spectral gap makes the embedding less sensitive to perturbations of the underlying shapes. The result also reveals the role of the diffusion parameters: smaller diffusion scales may capture finer geometric structure, but can lead to a larger Lipschitz constant in the HDM construction and hence greater sensitivity to perturbations.

\begin{Lemma}[Spectral stability of the fiber bundle embedding]
\label{lemma:spectral_stability}
Let $\mathbf{W}^{(k)}$ and $\mathbf{W}^{(k+1)}$ be the HDM matrices at two successive iterations, and let
$\Psi^{(k)}$ and $\Psi^{(k+1)}$ denote the matrices whose columns span the corresponding top $d$-dimensional eigenspaces. Assume that $
\alpha=\lambda_L-\lambda_{L+1}>0 $ is a spectral gap separating the top $d$ eigenvalues from the remainder of the spectrum. 
Define
$\operatorname{dist}\bigl(\Psi^{(k+1)},\Psi^{(k)}\bigr) :=\left|\sin\Theta\bigl(\Psi^{(k+1)},\Psi^{(k)}\bigr)\right|_F,$ where $\Theta$ is the diagonal matrix of principal angles between the two eigenspaces. Then
$$ \operatorname{dist}\bigl(\Psi^{(k+1)},\Psi^{(k)}\bigr) \leq \frac{L_W}{\alpha} \left\| S^{(k+1)}-S^{(k)} \right\|_F, $$
where $L_W$ is the Lipschitz constant from Lemma~\ref{lemma:W_Lipschitz}, and $\operatorname{dist}$ denotes the distance between the corresponding $d$-dimensional eigenspaces.
\end{Lemma}

\begin{proof}
Let us denote $\mathbf{E} = \mathbf{W}^{(k+1)}-\mathbf{W}^{(k)}.$ By the Davis--Kahan sin$\Theta$ theorem, see \cite{davis1970rotation}, we have that $\operatorname{dist} \bigl(\Psi^{(k+1)},\Psi^{(k)}\bigr) \leq \frac{\|\mathbf{E}\|_F}{\alpha}.$ By Lemma~\ref{lemma:W_Lipschitz},$$
\|\mathbf{E}\|_F = \left\| \mathbf{W}^{(k+1)}-\mathbf{W}^{(k)} \right\|_F \leq L_W \left\| S^{(k+1)}-S^{(k)} \right\|_F.$$
Combining the two inequalities gives $\operatorname{dist}\bigl(\Psi^{(k+1)},\Psi^{(k)}\bigr)\leq\frac{L_W}{\alpha}\left|S^{(k+1)}-S^{(k)}\right|_F.$
\end{proof}

\subsection{Convergence of IRSR}

The previous lemmas establish stability, but they do not by themselves establish monotonic decrease of the HBDD distance. In particular, the barycentric pull-back is not automatically a gradient step for HBDD. Let us state this in the next lemma.

\begin{Lemma}[Monotonicity of the HBDD distance]
\label{lemma:HBDD_descent}
Without loss of generality let $S_{1}$ be the fixed template and let $S_i^{(k+1)}$ be obtained from $S_i^{(k)}$ by the weighted pull-back step of Algorithm~\ref{alg:Alg1_}. Assume that the projection step in the HBDD embedding produces a minimizing correspondence, and that the barycentric pull-back does not increase the corresponding HBDD discrepancy. Then
$$d_{\mathrm{HBDD}} \bigl(S_{1},S_i^{(k+1)}\bigr) \leq d_{\mathrm{HBDD}} \bigl(S_{1},S_i^{(k)}\bigr). $$
Consequently, the aggregate HBDD energy $\mathcal E(\mathcal S^{(k)}) := \sum_{i=1}^K d_{\mathrm{HBDD}}\bigl(S_{1},S_i^{(k)}\bigr)^2$ is non-increasing with respect to $k$.
\end{Lemma}

\begin{proof}
At iteration $k$, the projection step selects, for each template point $p_{1,j}^{(k)}$, a point $\hat p_{i,j}^{(k)}$ on the target embedding that minimizes the HBDD embedding-space distance. Thus the resulting correspondence is no worse than the current correspondence.

The barycentric pull-back then updates the physical point according to equation (\ref{eq:Iterative_update}). By the assumed non-expansiveness of this pull-back with respect to the HBDD discrepancy, the update cannot increase the corresponding distance. Hence
$$d_{\mathrm{HBDD}} \bigl(S_{1},S_i^{(k+1)}\bigr) \leq d_{\mathrm{HBDD}} \bigl(S_{1},S_i^{(k)}\bigr).$$
Summing over $i$ gives $ \mathcal E(\mathcal S^{(k+1)}) \leq \mathcal E(\mathcal S^{(k)}).$
\end{proof}

\textbf{Proof of the main theorem \ref{thm:IRSR_convergence}:} 
We are now ready to prove Theorem \ref{thm:IRSR_convergence}.
\begin{proof}
By Lemma~\ref{lemma:HBDD_descent}, each pull-back step does not increase the HBDD distance to the fixed template. Therefore,
$d_{\mathrm{HBDD}} \bigl(S_{1},S_i^{(k+1)}\bigr) \leq d_{\mathrm{HBDD}} \bigl(S_{1},S_i^{(k)}\bigr) $ for every $i$. Consequently, $ \mathcal{E}(\mathcal{S}^{(k+1)}) \leq \mathcal{E}(\mathcal{S}^{(k)}). $ Since $\mathcal{E}\geq0$, the sequence ${\mathcal{E}(\mathcal{S}^{(k)})}$ is monotone decreasing and bounded below. Hence it converges to some finite limit $ \mathcal{E}_\infty\geq0.$ Next, Lemma~\ref{Lemma:closeX} ensures that each physical update remains within the local neighborhood in which the preceding stability estimates hold. By Lemma~\ref{lemma:W_Lipschitz},
$$\left\| \mathbf W^{(k+1)}-\mathbf W^{(k)} \right\|_F \leq L_W \left\| \mathcal{S}^{(k+1)}-\mathcal{S}^{(k)} \right\|_F. $$ 
Since the spectral gap is uniformly bounded below by $\alpha_0>0$, Lemma~\ref{lemma:spectral_stability} gives
$$ \operatorname{dist}  \bigl(\Psi^{(k+1)},\Psi^{(k)} \bigr) \leq \frac{L_W}{\alpha_0}
\left\| \mathcal{S}^{(k+1)}-\mathcal{S}^{(k)} \right\|_F.$$
Thus the spectral coordinate system varies continuously with the physical configuration and remains stable throughout the iteration.

Finally, the configurations remain in a compact neighborhood by assumption. Hence the sequence ${\mathcal{S}^{(k)}}$ has accumulation points. Let $\mathcal{S}^*$ be such an accumulation point. Since the HBDD energy is non-increasing and the update and HBDD distance are continuous in the neighborhood under consideration, a non-stationary accumulation point would admit a further descent step, contradicting the convergence of  $\mathcal{E}(\mathcal{S}^{(k)}) $ to $\mathcal{E}_\infty$. Therefore every accumulation point is a stationary point of $\mathcal{E}$. This proves convergence of the HBDD energy and stationarity of the limiting configurations.
\end{proof}

\subsection{Convergence of IRSR under bounded noise}
\label{sec:noisy_convergence}

The noiseless analysis provides the deterministic convergence mechanism underlying IRSR. In particular, it establishes that the geometric update induces sufficient descent of the HBDD energy and that the resulting sequence of shapes has controlled successive displacements. This analysis also identifies the stability properties required of the HDM representation and the local correspondence construction.

We next show that this mechanism is robust to measurement noise. Rather than assuming a noisy descent inequality directly, we quantify how bounded perturbations propagate through the successive stages of the algorithm: from the point-cloud geometry to the HDM matrix, from the HDM matrix to its spectral representation, and from the spectral representation to the local update. These stability estimates allow the noiseless descent argument to be transferred to the noisy setting, yielding a perturbed descent inequality with an error term of order \(O(\sigma^2)\).

Let $$
\widetilde{x}_{i,j}
=
x_{i,j}+\eta_{i,j},
\text{ }
\|\eta_{i,j}\|\leq\sigma,
$$ where $x_{i,j}$ denotes the corresponding noiseless point and $\eta_{i,j}$ is the measurement error. We denote the noisy
configuration by $\widetilde{\mathcal S} = \left\{ \widetilde S_1,\ldots, \widetilde S_K \right\}.$ As in the noiseless setting, the HDM matrix and its spectral representation are recomputed at every iteration. Thus, measurement noise affects the HDM matrix, its eigenvectors and eigenvalues, and consequently the spectral coordinates used to construct the local weights. We first establish stability of these quantities and then transfer the descent argument of the noiseless analysis to the noisy setting. Throughout this section, we assume that all iterates remain in a compact neighborhood in which the projection maps and the continuous Procrustes distance are locally Lipschitz. We also assume that the relevant spectral gap is uniformly bounded below by $\lambda_L^{(k)}-\lambda_{L+1}^{(k)} \geq \alpha_0>0.$

\begin{Lemma}[Stability of the HDM representation under
initial perturbations]
\label{Lemma:noisy_HDM_stability}

Let $S^{(0)}$ and $\widetilde S^{(0)}$ denote the
original and perturbed initial configurations,
respectively, satisfying
\[ \widetilde x_{i,j}^{(0)} = x_{i,j}^{(0)}+\eta_{i,j}, \qquad \|\eta_{i,j}\|\leq \sigma.\]
Let $S^{(k+1)}$ and $\widetilde S^{(k+1)}$ be the shape resulted after applying the IRSR on the noise free shape $S^{(k)}$, or noisy shape $\widetilde S^{(k)}$ accordingly. Assume that both sequences remain in a neighborhood. Then
\[ \|W(\widetilde S^{(k)})-W(S^{(k)})\|_F \leq L_W\|\widetilde S^{(k)}-S^{(k)}\|_F. \]

Furthermore, if the retained eigenspace of the symmetric HDM operator is separated from the remaining
spectrum by a uniform spectral gap $\alpha>0$, then, for sufficiently small perturbations, 
\[ \operatorname{dist} (\widetilde \Psi^{(k)},\Psi^{(k)}) \leq \frac{CL_W}{\alpha} \|\widetilde S^{(k)}-S^{(k)}\|_F,\]
where $C>0$ is independent of $k$ and $\sigma$. 

In particular, at initialization, $\|W(\widetilde S^{(0)})-W(S^{(0)})\|_F
\leq C_W\sigma,$ and $ \operatorname{dist} (\widetilde \Psi^{(0)},\Psi^{(0)}) \leq \frac{CC_W}{\alpha}\sigma. $

\end{Lemma}

\begin{proof}

By Lemma \ref{lemma:W_Lipschitz}, the HDM construction is locally Lipschitz with respect to the point-cloud configuration.
Consequently, at each iteration,
\[ \|W(\widetilde S^{(k)})-W(S^{(k)})\|_F \leq L_W\|\widetilde S^{(k)}-S^{(k)}\|_F. \]

Applying the spectral perturbation estimate of Lemma \ref{lemma:spectral_stability} gives
\[
\begin{aligned}
\operatorname{dist}
(\widetilde \Psi^{(k)},\Psi^{(k)})
\leq
\frac{CL_W}{\alpha}
\|\widetilde S^{(k)}-S^{(k)}\|_F.
\end{aligned}
\]

At initialization, the bounded perturbation assumption implies
\[
\begin{aligned}
\|\widetilde S^{(0)}-S^{(0)}\|_F^2
=
\sum_{i=1}^{K}\sum_{j=1}^{N_i}
\|\eta_{i,j}\|^2 
\leq \sum_{i=1}^{K}N_i \sigma^2.
\end{aligned}
\]

Next, since we already established that IRSR is locally Lipschitz, we can say that 
\[
\begin{aligned}
\|\widetilde S^{(k)}-S^{(k)}\|_F
&\leq L_T^k
\|\widetilde S^{(0)}-S^{(0)}\|_F
&\leq L_T^k\sqrt{\sum_{i=1}^{K}N_i} \sigma.
\end{aligned}
\]
Setting $C_W=L_W\sqrt{\sum_{i=1}^{K}N_i }$ gives the desired initial perturbation bounds.
\end{proof}

\paragraph{Convergence properties of perturbed initialization.}
Since measurement noise is introduced only into the initial sampling, the perturbed configurations evolve according to the same IRSR update operator as in the noiseless setting. Consequently, the convergence properties established above remain valid, provided that the perturbed iterates satisfy the assumptions of the theorem. This result establishes convergence properties under perturbed initialization, but does not imply that the perturbed and unperturbed trajectories converge to the same configuration. The ability of IRSR to recover accurate correspondences from perturbed sampling is investigated numerically in Section \ref{sec:Numerical_Examples}.

\subsection{Convergence rates under perturbed initialization}

We now consider the behavior of IRSR when the initial sampling is perturbed. Let $S^{(0)}$ and $\widetilde S^{(0)}$ denote the original and perturbed initial configurations, respectively. Since no additional noise is introduced during the iterations, both configurations evolve according to the same IRSR update operator. As before  $S^{(k+1)}$ and $\widetilde S^{(k+1)}$ results after applying the IRSR on the noise free shape $S^{(k)}$, or noisy shape $\widetilde S^{(k)}$ accordingly. Consequently, provided that the assumptions of the noiseless analysis remain valid along both trajectories, the convergence analysis applies equally to either initialization. In what follows we introduced \(Z\) as a generic notation representing either the original sequence \(S^{(k)}\) or the perturbed sequence \(\widetilde S^{(k)}\). We next quantify the rate of decay of the iterative displacements under an additional sufficient-descent condition.

\begin{Theorem}[Convergence rates of the iterative updates]
\label{Thm:convergence_rate}

Let $Z^{(k+1)}$  be the shape resulted after applying the IRSR on the shape $Z^{(k)}$,. Let us look on the sequence $Z^{(k+1)}$  generated by IRSR, where $Z^{(0)}$ corresponds to either the original or the perturbed initial configuration. Assume that the iterates remain in a neighborhood in
which the hypotheses of the noiseless analysis hold,
and that there exists a constant $c>0$, independent
of $k$, such that
\[
E(Z^{(k)})-E(Z^{(k+1)})
\geq
c\|Z^{(k+1)}-Z^{(k)}\|_F^2.
\]

Then the HBDD energy converges to a finite limit $E_\infty$, and for every $m\geq1$,
\[
\frac{1}{m}\sum_{k=0}^{m-1}
\|Z^{(k+1)}-Z^{(k)}\|_F^2
\leq
\frac{E(Z^{(0)})-E_\infty}{cm}.
\]

Consequently,
\[
\min_{0\leq k<m}
\|Z^{(k+1)}-Z^{(k)}\|_F
\leq
\sqrt{\frac{E(Z^{(0)})-E_\infty}{cm}}
=
O(m^{-1/2}).
\]

Furthermore, $
\lim_{k\to\infty}
\|Z^{(k+1)}-Z^{(k)}\|_F=0.
$
If $T$ is continuous, every accumulation point of the sequence is a fixed point of the IRSR operator.

\end{Theorem}

\begin{proof}

Since noise is introduced only at initialization, both the original and perturbed configurations evolve according to the same IRSR update operator. Thus, the sufficient-descent condition applies to either trajectory. Since $E$ is nonnegative and non-increasing, the
sequence $E(Z^{(k)})$ converges to a finite limit $E_\infty\geq0$. Summing the sufficient-descent inequality over $k=0,\ldots,m-1$ yields
\[
\begin{aligned}
c\sum_{k=0}^{m-1}
\|Z^{(k+1)}-Z^{(k)}\|_F^2
&\leq
\sum_{k=0}^{m-1}
\left(E(Z^{(k)})-E(Z^{(k+1)})\right)\\
&=
E(Z^{(0)})-E(Z^{(m)})\\
&\leq
E(Z^{(0)})-E_\infty.
\end{aligned}
\]

Dividing by $cm$ gives the bound on the average
squared displacement. Since
\[
\min_{0\leq k<m}
\|Z^{(k+1)}-Z^{(k)}\|_F^2
\leq
\frac{1}{m}\sum_{k=0}^{m-1}
\|Z^{(k+1)}-Z^{(k)}\|_F^2 \le \frac{1}{m}
\frac{E(Z^{(0)})-E_\infty}{c}
<\infty.,
\]
the claimed rate follows by taking square roots, and the right inequality follows when letting $m\to\infty$.
Consequently, $
\|Z^{(k+1)}-Z^{(k)}\|_F\to0.$ Finally, let $Z^*$ be an accumulation point, with
$Z^{(k_\ell)}\to Z^*$. By continuity of IRSR operator,
\[
IRSR(Z^*)
=
\lim_{\ell\to\infty}IRSR(Z^{(k_\ell)})
=
\lim_{\ell\to\infty}Z^{(k_\ell+1)}
=
Z^*.
\]
Hence every accumulation point is a fixed point of
the IRSR update operator.

\end{proof}

\section{Numerical examples}
\label{sec:Numerical_Examples}

This section evaluates the proposed IRSR framework at increasing levels of geometric complexity. We begin with a controlled synthetic example in which the underlying shape space and ground-truth correspondence are known exactly. This setting allows us to examine the ability of IRSR to recover a common parametrization from imperfectly registered samples and to study its behavior under increasing perturbations. We then consider a collection of anatomical surfaces, where the correspondence is not known a priori, and demonstrate the ability of IRSR to refine an initial sampling using the collective geometry of the shape space.

For the weighting strategies considered in Section~\ref{sec:Weights_Selection}, for the anatomical surfaces experiments are performed after projecting the HDM embeddings onto the estimated underlying manifold. We compare three weighting schemes: barycentric weights, Gaussian weights, and curvature-aware Gaussian weights based on the AriaDNE descriptor. Unless otherwise stated, the same initial correspondence and HDM representation are used for all methods.

\subsection{Test Case 1: Recovery of a common parameterization
under nonuniform sampling}

\begin{figure}[H]
\centering
\includegraphics[width=0.8\textwidth,keepaspectratio] {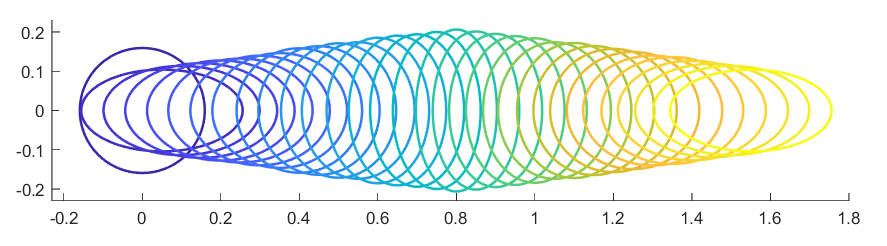}
\caption{Synthetic fiber-bundle dataset consisting of 32 ellipses of equal circumference and varying eccentricities, each represented by 100 equidistant arc-length samples.}
\label{fig:base_bundle}
\end{figure}

We first consider a controlled two-dimensional shape-space model in which the individual fibers are ellipses with identical total arc length and principal axes aligned with the $x$- and $y$-axes in $\mathbb{R}^2$. The ellipses vary continuously in eccentricity and are organized along a circular base manifold; see Figure~\ref{fig:base_bundle}. This construction provides a simple yet nontrivial setting in which both the geometry of the individual fibers and their organization in shape space are known, allowing us to investigate the recovery of a common parameterization under controlled sampling perturbations.  The ellipses are generated according to
\begin{equation}
x_{i,\ell} = \rho_\ell
\left(
[2+\cos(s_\ell)]\cos(t_{i,\ell}),
[2+\sin(s_\ell)]\sin(t_{i,\ell})
\right),
\label{eqn:toy_model_definition}
\end{equation}
where $\rho_\ell$ is chosen so that every fiber $F_\ell$ has the same total arc length $L$. The parameters $s_\ell\in[0,2\pi)$ determine the location of the fibers on the base manifold, while $t_{i,\ell}\in[0,2\pi)$ parameterizes the corresponding ellipse. On each fiber, the parameters $t_{i,\ell}$ are chosen deterministically so that consecutive points are separated by exactly $L/N$ in arc length, with $t_{1,\ell}=0$ for all $\ell$. Similarly, the fibers are placed at equal Procrustes distance intervals along the base manifold, such that \[ D_{\ell,\ell+1}=D_{k,k+1}, \qquad \forall\,k,\ell, \] with cyclic indexing. In total, the dataset consists of 32 ellipses, each represented by $N=100$ points. The common arc-length parameterization establishes an exact ground-truth correspondence between the fibers, which defines the reference parallel transport in this model.

\vspace{-1cm}

\paragraph{Sampling perturbations.}
To evaluate the robustness of IRSR to imperfect initial correspondences, we perturb the arc-length locations of the points while preserving the underlying geometry of each fiber. Let $u_i=(i-1)L/N$, for $i=1,\ldots,N$, denote the ground-truth arc-length coordinates. The perturbed coordinates are generated according to
\begin{equation}
\tilde{u}_{i,\ell}
=
\left(
u_i+\sigma\frac{L}{N}\xi_{i,\ell}
\right)\bmod L,
\qquad
\xi_{i,\ell}\overset{\mathrm{iid}}{\sim}\mathcal{N}(0,1),
\label{eq:arclength_noise}
\end{equation}
where $\sigma$ controls the magnitude of the perturbations relative to the original sampling interval. The perturbed coordinates are mapped back to their respective ellipses by numerically inverting the arc-length parameterization. The first ellipse, $S_1$, remains unperturbed and serves as the reference fiber for propagating the sampling to the remaining fibers. This construction ensures that the perturbation model is independent of the eccentricity of the individual ellipses and isolates the effect of sampling irregularities from geometric noise.

\paragraph{Experimental setup and evaluation.}
We consider five noise levels, $\sigma\in\{0.05,0.1,0.2,0.4,0.5\}$. For each noise level, IRSR is initialized with the perturbed samples and applied iteratively using two interpolation schemes: linear interpolation based on barycentric coordinates and Gaussian-weighted interpolation. To isolate the effect of the interpolation scheme from geometric distortion, the updated points are projected back onto their respective original ellipses.

Since the reference fiber is uniformly sampled in arc length, successful registration should recover this uniform spacing across the remaining fibers. We quantify the recovery using the relative mean absolute error percentage (MAE) and root mean squared error percentage (RMSE) of consecutive arc-length intervals with respect to the ground-truth spacing $\Delta u=L/N$. For each fiber $F_\ell$, we define $\mathrm{MAE}_\ell = \frac{100}{M} \sum_{i=1}^{M} \left| \frac{\Delta u_{i,\ell}-\Delta u}{\Delta u} \right|, \mathrm{RMSE}_\ell = 100\sqrt{ \frac{1}{M} \sum_{i=1}^{M} \left( \frac{\Delta u_{i,\ell}-\Delta u}{\Delta u} \right)^2},$ where $\Delta u_{i,\ell}$ denotes the signed arc-length interval between consecutive points and $M$ is the number of evaluated intervals. The periodicity of the arc-length coordinates is accounted for  while preserving the original point ordering, so that local correspondence reversals are also  penalized.

We report the mean and standard deviation of these errors across the 31 target fibers (keeping aside $S_1$ the fiber used for the points propagation). For each noise level and interpolation scheme, the recovery errors are evaluated at selected iterations within the decreasing phase of the RMSE trajectory. The reported values therefore characterize the achieved recovery accuracy rather than asymptotic convergence.

\vspace{1cm}
\begin{table*}[h]
\centering
\caption{Recovery of uniform arc-length sampling under different noise levels using barycentric and Gaussian interpolation. Errors are reported as percentages of the uniform arc-length spacing, with mean $\pm$ standard deviation computed across the target ellipses. Bold values indicate the lower mean error between the two interpolation schemes.}
\label{tab:ellipse_noise_recovery}
\small
\begin{tabular}{c|ccc|ccc}
\toprule
& \multicolumn{3}{c|}{MAE (\%)} & \multicolumn{3}{c}{RMSE (\%)} \\
$\sigma$
& Initial & Barycentric & Gaussian & Initial & Barycentric & Gaussian \\
\midrule
0.05 & $5.615\pm0.538$ & $\mathbf{0.298}\pm0.200$ & $0.795\pm0.344$ & $7.017\pm0.663$ & $\mathbf{0.386}\pm0.267$ & $1.040\pm0.482$ \\
0.10 & $11.229\pm1.076$ & $\mathbf{0.644}\pm0.437$ & $0.814\pm0.280$ & $14.034\pm1.325$ & $\mathbf{0.829}\pm0.573$ &  $1.048\pm0.390$ \\
0.20 & $22.429\pm2.064$ & $1.260\pm0.818$ & $\mathbf{1.219}\pm0.428$ &  $28.023\pm2.531$ & $1.626\pm1.074$ & $\mathbf{1.553}\pm0.570$ \\
0.40 & $44.916\pm4.304$ & $2.588\pm1.649$ & $\mathbf{1.868}\pm0.686$ &  $56.136\pm5.301$ & $3.332\pm2.138$ & $\mathbf{2.345}\pm0.897$ \\
0.50 & $56.145\pm 5.380$ & $3.210\pm2.065$ & $\mathbf{2.126}\pm0.800$ & $70.170\pm6.626$ & $4.131\pm2.678$ & $\mathbf{2.657}\pm1.031$ \\
\bottomrule
\end{tabular}
\end{table*}

\paragraph{Results.}
Table~\ref{tab:ellipse_noise_recovery} summarizes the relative arc-length errors (given in percentage) before and after registration for both interpolation schemes. Under the perturbation model in Equation~\eqref{eq:arclength_noise}, the relative error in the unwrapped consecutive arc-length intervals is $ \frac{\Delta\tilde{u}_{i,\ell}-\Delta u}{\Delta u} = \sigma(\xi_{i+1,\ell}-\xi_{i,\ell}).$ Consequently, $  \mathbb{E}\left[
\left( \frac{\Delta\tilde{u}_{i,\ell}-\Delta u}{\Delta u} \right)^2 \right] =2\sigma^2, $ yielding a theoretical relative RMS spacing error of
$\sqrt{2}\sigma$, in close agreement with the initial errors observed in our experiments.

Both interpolation schemes substantially reduce the initial sampling irregularities across all tested noise levels. Barycentric interpolation achieves a nearly constant relative reduction in the mean RMSE of approximately $94\%$, despite a tenfold increase in the magnitude of the initial perturbations. In contrast, the relative error reduction achieved by Gaussian interpolation increases with the noise level, from $85.2\%$ at $\sigma=0.05$ to $96.2\%$ at $\sigma=0.5$.

The results further reveal a noise-dependent trade-off between the two interpolation schemes. While barycentric interpolation achieves higher accuracy at low noise levels, Gaussian interpolation becomes increasingly advantageous as the magnitude of the perturbations increases. In particular, at $\sigma=0.5$, Gaussian interpolation reduces the mean RMSE by $35.7\%$, the worst-case RMSE across ellipses by $57.6\%$, and the standard deviation of the RMSE by $61.5\%$ relative to barycentric interpolation. This behavior is consistent with a bias--variance trade-off inherent in the interpolation process. Linear interpolation provides local interpolation precision, which is particularly beneficial when the initial parameterization is close to the desired one. Gaussian interpolation, by incorporating information from a larger neighborhood, provides additional regularization that may reduce sensitivity to local correspondence errors. At low noise levels, however, the bias introduced by this averaging may outweigh its regularization benefits.

\begin{figure}[H]
\centering
\includegraphics[width=0.75\textwidth,keepaspectratio]
{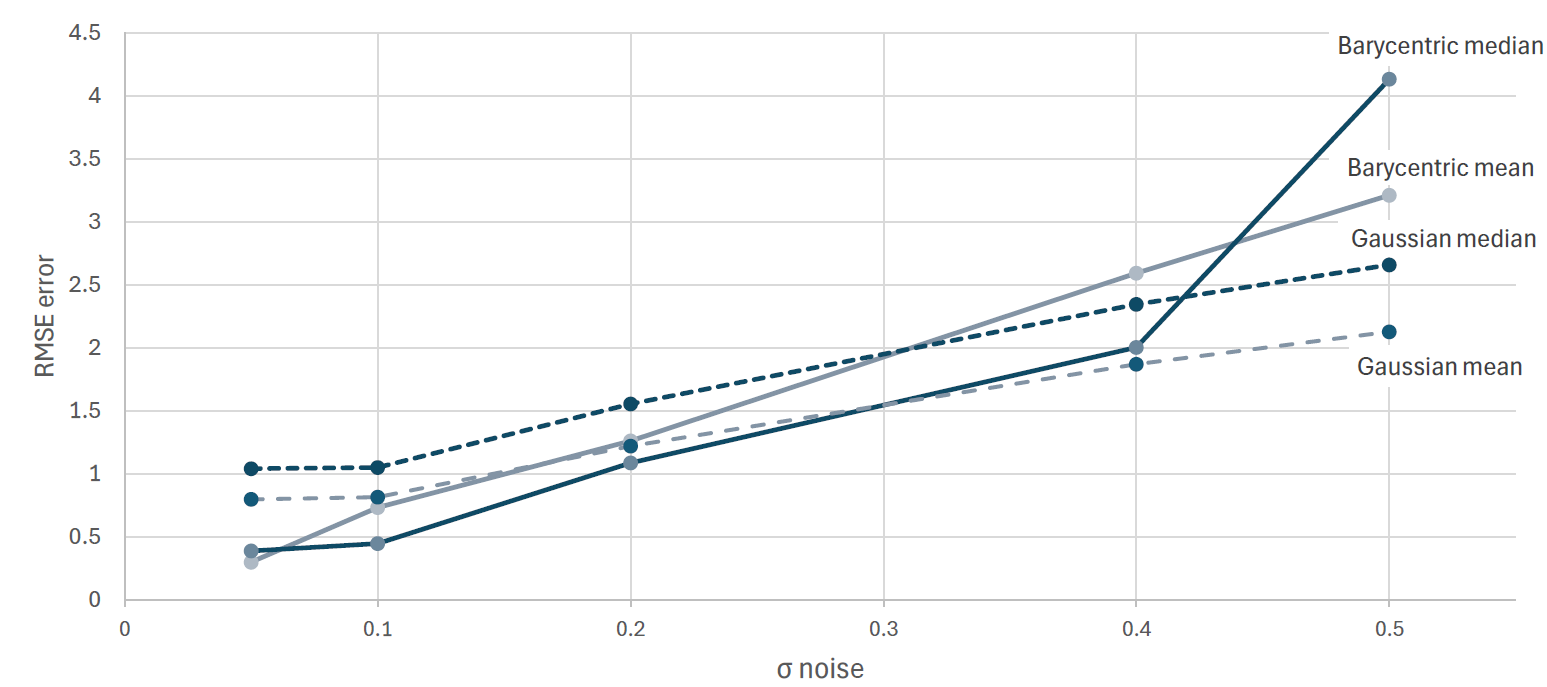}
\caption{Mean and median relative arc-length RMSE (\%) after IRSR as a function of the noise magnitude $\sigma$, using barycentric (solid lines) and Gaussian (dashed lines) interpolation. While barycentric interpolation exhibits an approximately linear dependence on the noise magnitude, Gaussian interpolation provides stronger noise attenuation at higher noise levels.}
\label{fig:rmse_vs_noise}
\end{figure}

As illustrated in Figure~\ref{fig:rmse_vs_noise}, the residual mean and median RMSE  (\%) obtained using barycentric interpolation exhibit an approximately linear dependence on the noise magnitude $\sigma$. In particular, the mean residual RMSE is empirically
approximated by $0.083\sigma$, when expressed as a fraction of the uniform arc-length spacing. This behavior suggests that linear IRSR attenuates sampling perturbations by an approximately constant factor over the tested noise range.

\vspace{-1cm}

\begin{figure}[H]
\centering
\captionsetup[subfloat]{farskip=0pt,captionskip=0pt,
aboveskip=0pt}
\subfloat[][]{
\includegraphics[width=0.3\textwidth]
{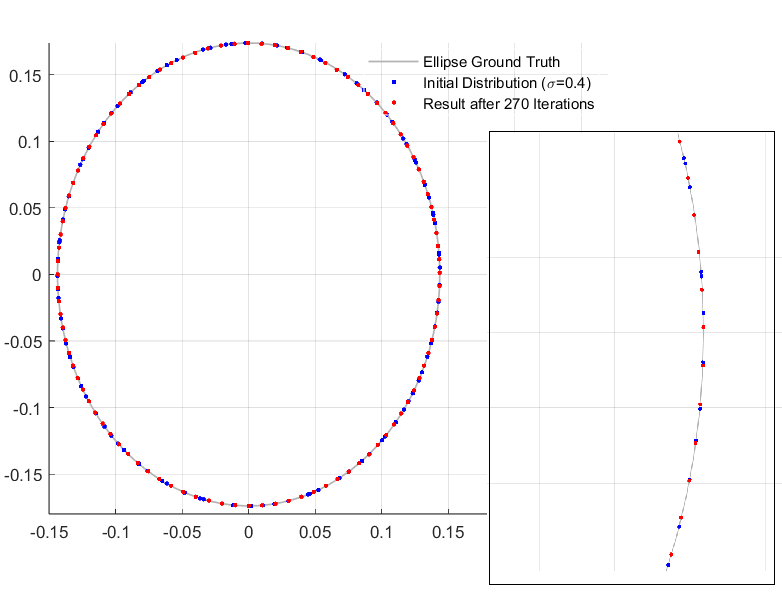}}
\subfloat[][]{
\includegraphics[width=0.6\textwidth]
{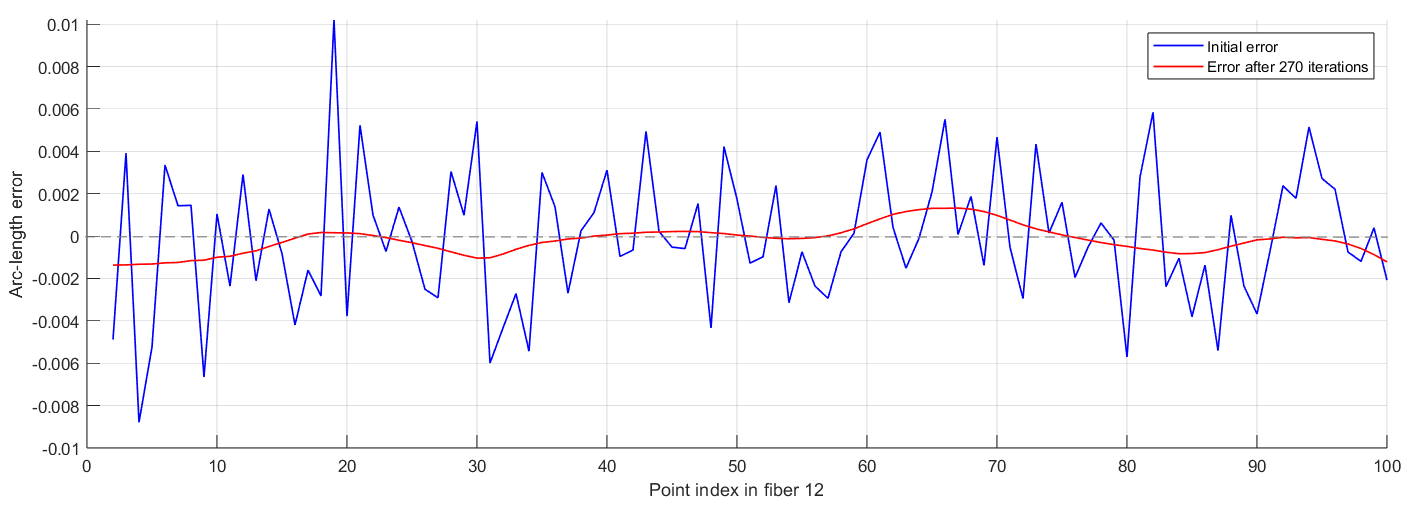}}
\caption{Recovery of the ground-truth parameterization on a representative fiber for $\sigma=0.4$. Left: initial perturbed samples (blue) and recovered samples after 270 IRSR iterations (red), with a magnified region highlighting the recovery of uniform arc-length spacing. Right: corresponding pointwise arc-length errors $e_i=u_i-u_i^{\mathrm{GT}}$. The reduction in both error magnitude and high-frequency fluctuations illustrates the implicit regularization effect of IRSR.}
\label{fig:rmse_figre12}
\end{figure}

While the spacing errors quantify the recovery of uniform arc-length sampling, they do not directly assess the recovery of individual point correspondences. To complement these measures, Figure~\ref{fig:rmse_figre12} presents the pointwise arc-length errors on a representative fiber for $\sigma=0.4$. IRSR not only reduces the magnitude of the initial perturbations but also substantially changes their structure: the high-frequency fluctuations are strongly suppressed, leaving a small, smoothly varying residual. This observation suggests a diffusion-like regularization mechanism underlying the iterative correspondence recovery. 

\vspace{-1cm}

Not surprising, higher initial noise levels generally require more registration iterations to achieve accurate recovery. However, prolonged application of Gaussian interpolation may eventually increase the recovery error, even when the underlying geometry is preserved through projection onto the original manifold. This suggests that geometric preservation alone is insufficient to eliminate cumulative interpolation bias and highlights the importance of an appropriate stopping criterion.

\paragraph{Can IRSR be accelerated by freezing the HDM representation?} Since recomputing the HDM operator and its eigendecomposition at each iteration is computationally expensive, a natural question is whether the initial spectral representation can be retained throughout the registration process. To investigate this, we construct the HDM representation only once and evaluate it at the newly generated physical points using linear interpolation of the original spectral coordinates. While this strategy eliminates repeated eigendecompositions, the numerical results reveal a substantial loss of registration accuracy. For $\sigma=0.1$ and $\sigma=0.4$, the relative arc-length RMSE rapidly stagnates after the first 1-5 iterations at approximately $12.2\%$ and $49.7\%$, respectively, whereas the full IRSR achieves substantially lower residual errors. These observations highlight the importance of the feedback mechanism underlying IRSR: refining the correspondence alone is insufficient, and progressively updating the shape-space representation is essential for achieving accurate registration in this benchmark.

\paragraph{Main findings.}
Beyond demonstrating registration accuracy, this experiment reveals five important properties of IRSR. First, it reveals an implicit regularization property of IRSR: nearly uniform arc-length sampling is recovered without being explicitly imposed, accompanied by a suppression of high-frequency pointwise errors. Barycentric interpolation achieves an approximately constant noise attenuation factor across a tenfold increase in the initial perturbation magnitude, demonstrating empirical robustness to sampling irregularities. The choice of interpolation scheme, however, introduces a noise-dependent trade-off: barycentric interpolation provides greater accuracy at low noise levels, whereas Gaussian interpolation offers stronger noise attenuation and reduced variability across fibers at higher noise levels. These benefits, together with the potential accumulation of interpolation
bias under prolonged Gaussian interpolation, motivate adaptive strategies that balance local precision, regularization, and iterative stability.
Finally, the rapid stagnation observed with a frozen HDM representation highlights the importance of the feedback mechanism between correspondence refinement and spectral reconstruction, demonstrating the added value of iteratively updating the shape-space representation.

\subsection{Test Case 2: Registration of a collection of anatomical surfaces}
\label{sec:teeth_experiment}

We next turn to a collection of real anatomical surfaces, where the geometric variability is substantially richer than in the controlled synthetic setting. The dataset consists of 50 second molars from five monkey genera, with 10 specimens per genus; further details on the dataset are provided in \cite{gao2015hypoelliptic}. Each tooth is represented by approximately 5,000 points. To emulate a realistic registration problem in which only a coarse initial correspondence is available, we subsample 500 points from each surface, distributed approximately uniformly over the tooth, including its boundary. An initial correspondence is then established across the collection. This correspondence is deliberately only approximate and serves as the starting point for IRSR.

\begin{figure}[H]
\centering
\includegraphics[width=0.9\textwidth]{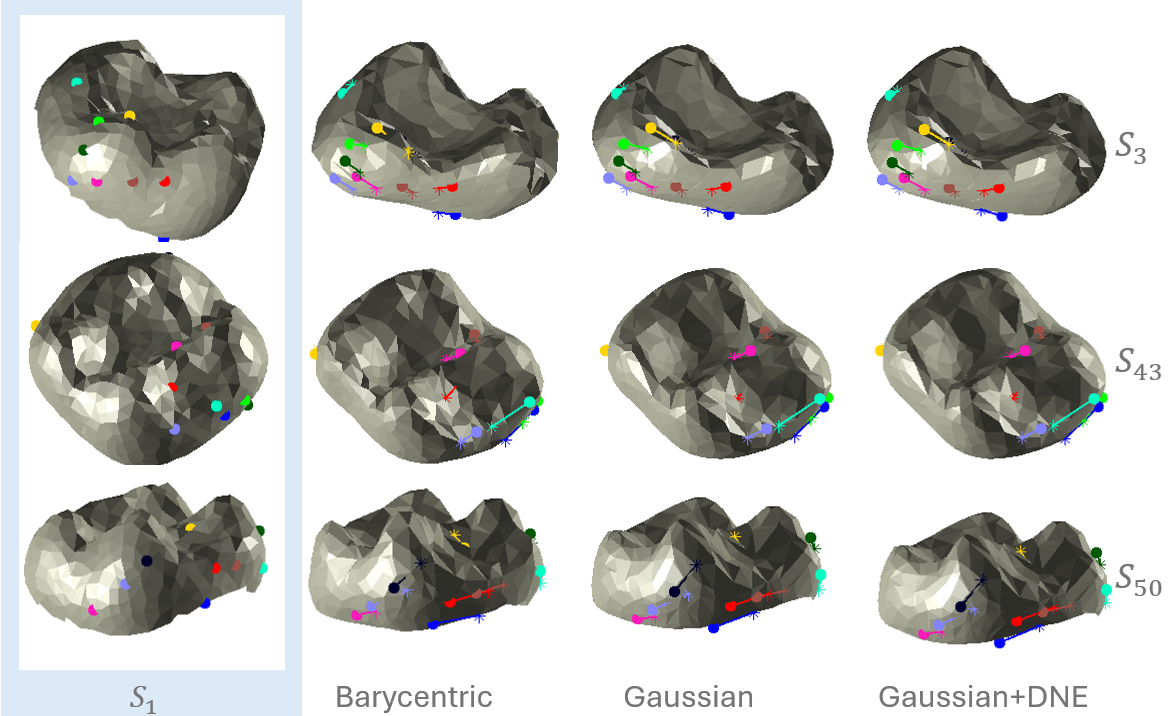}
\caption{Fine re-registration of 500 points propagated from the template $S_1$ to the collection of 50 anatomical surfaces. The leftmost column shows the template tooth $S_1$; the remaining columns show the results obtained using barycentric, Gaussian, and Gaussian--DNE weighting, respectively. The rows correspond to three representative surfaces. Solid circles denote the initial samples, while asterisks denote the corresponding points obtained after IRSR. Matching points are shown with the same color and connected by line segments to visualize their displacement. The displayed points are those undergoing the largest changes, and the surfaces are jointly rotated to make these displacements more apparent. The displayed surfaces correspond to the new point clouds constructed by IRSR rather than the original discretizations.}
\label{fig:50teethprop}
\end{figure}

The template surface $S_1$, belonging to the genus Callicebus, serves as the reference sampling for this experiment. 
At each iteration, the HDM representation is recomputed from the entire collection of surfaces. The 500 points of the template are then propagated through the resulting common shape-space representation and pulled back onto each individual surface. Thus, IRSR does not merely adjust the locations of the originally sampled points. Instead, it constructs a new sampling of each surface, determined by the evolving geometry of the collection. The surfaces displayed in Figure~\ref{fig:50teethprop} are precisely these newly constructed point clouds.

Figure~\ref{fig:50teethprop} presents the IRSR registration results for three teeth selected from the collection: $S_3$ (Alouatta), $S_{43}$ (Saimiri), and $S_{50}$ (Saimiri), each registered to the template surface $S_1$. The columns correspond, from left to right, to the template and the three weighting strategies: barycentric, Gaussian, and Gaussian--DNE. The rows correspond to the three selected surfaces. For each surface, the solid circles indicate the initial samples, while the asterisks indicate the corresponding points generated after registration. Points with the same color represent the same propagated template point, and connecting segments visualize its displacement. To make the effect of the registration particularly transparent, we display the 10 points that undergoing the largest changes on each surface, and jointly rotate the surfaces to provide a clearer view of the resulting displacements.

Several features of the registration are immediately apparent. The propagated points do not undergo a uniform displacement, nor are their movements determined by a common deformation field prescribed in advance. Rather, each point responds to the local and global geometry encoded by the shape-space representation. For example, on $S_3$, two points move in opposite directions: the yellow point is displaced toward the right cusp, whereas the blue point moves in the opposite direction. On $S_{43}$, the cyan point undergoes a substantial displacement away from the cusp, while the nearby red point moves only slightly. On $S_{50}$, the purple point is displaced upward, while the red point shifts toward the opposite side of the cusp. These distinct motions illustrate an essential feature of IRSR: each point determines both the direction and the magnitude of its displacement from the collective geometric structure, rather than from the displacement of neighboring points.

The resulting correspondence is therefore not imposed point-by-point through an external matching rule. It emerges from the geometry shared by the entire collection. In this sense, the 500 points propagated from the template act as probes of the common shape space: each point seeks its corresponding location on every surface, while the evolving HDM representation continuously adapts to the geometry of the collection. The experiment demonstrates that IRSR can refine a deliberately coarse correspondence across substantial anatomical variation. More importantly, it produces a common sampling of all 50 teeth without requiring independent pairwise registration between every pair of surfaces. The resulting point clouds are therefore not merely aligned versions of the original discretizations; they constitute a new, collectively determined coordinate system for the anatomical surfaces.

\begin{figure}[H]
 \centering
	 \includegraphics[width=0.9\textwidth]{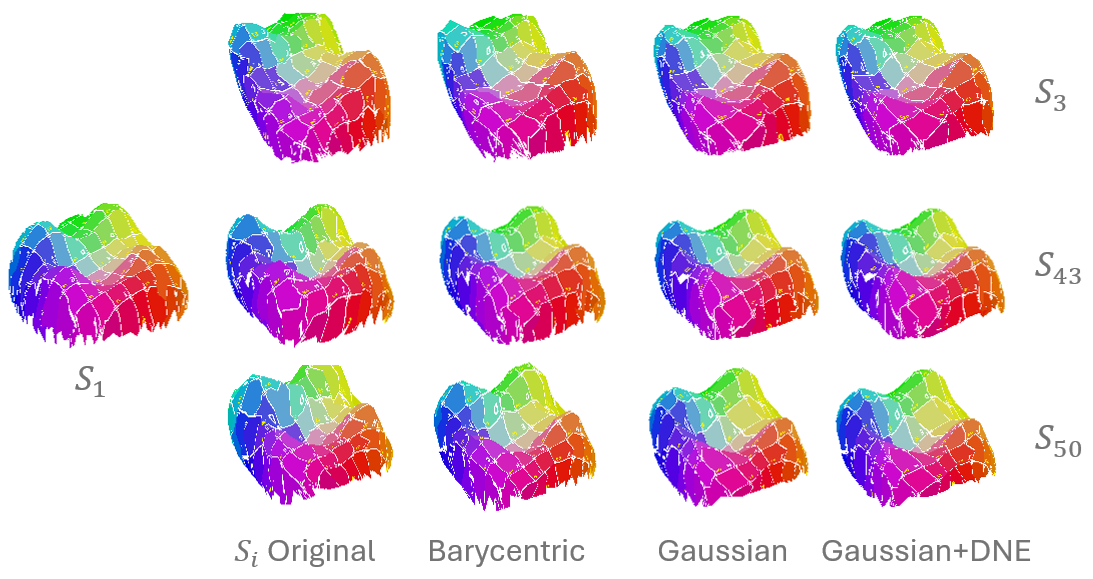}  
	\caption{Visualization of the structural correspondence induced by IRSR through texture propagation. The leftmost column shows the template surface $S_1$ with the original texture, followed by the original target surfaces $S_i$ and the corresponding textures propagated using barycentric, Gaussian, and Gaussian--DNE weighting (from left to right). The rows correspond to the three target teeth shown in Figure~\ref{fig:50teethprop}. The propagated textures provide a global visualization of the correspondence established by IRSR, revealing how geometrically corresponding regions of the template are mapped onto each target surface.}.
	\label{fig:50teethprop_2}
\end{figure}

To visualize the resulting correspondence at a larger scale, Figure~\ref{fig:50teethprop_2} presents the same registration principle through texture propagation. Here, a texture defined on the template surface $S_1$ is pushed forward to another tooth in the collection. The second column from the left shows the original template with its texture - determined by the initial correspondence, while the three rightmost columns show the texture propagated using the three weighting strategies. Rather than simply transporting the texture according to the original point sampling, IRSR redistributes it according to the geometric correspondence learned from the entire collection. The resulting textures provide an intuitive visualization of the structural correspondence established by the method. Regions of the target tooth receiving similar portions of the texture correspond to regions whose geometric structure is most closely related to that of the template. Thus, features that are separated in the original parameterization may be brought into correspondence when the collective shape geometry indicates that they play analogous structural roles. The texture propagation therefore offers a complementary view of the registration: while Figure~\ref{fig:50teethprop} displays the motion of individual points, Figure~\ref{fig:50teethprop_2} reveals the global organization of the correspondence across the surface.

\section{Discussion}

Registration of a collection of shapes is commonly approached through a sequence of pairwise alignments. Our results suggest a different perspective: when the shapes share structural features, the collection itself contains geometric information that can be used to establish correspondence. Rather than defining correspondences independently for each pair, \emph{Iterative Reweighted Shape Registration via Horizontal Random Walks} (IRSR) constructs a common representation of the collection and uses the geometry of the resulting shape space to propagate and refine correspondence.

A central feature of IRSR is that the shape-space representation is not fixed throughout the registration process. As the surfaces are updated, the HDM matrix and its spectral representation change as well. This raises a fundamental question that is separate from the registration problem itself: how sensitive is the HDM representation to perturbations of the underlying geometric data? Our theoretical analysis addresses this question by showing that, under local regularity assumptions, perturbations of the surfaces induce controlled perturbations of the HDM matrix and, provided a spectral gap is maintained, of its dominant eigenspace. Thus, the coordinate system used to define correspondence evolves continuously with the underlying shapes rather than changing arbitrarily from one iteration to the next.

This stability is important for the iterative nature of IRSR. The algorithm forms a feedback loop in which the surfaces determine the shape-space representation, while the shape-space representation determines how the surfaces are updated. The locality and geometric-fidelity results control the first part of this loop, while the spectral stability and convergence results control its propagation through the HDM representation. Together, these results provide a theoretical basis for repeatedly recomputing the shape-space representation during registration.

The experiments illustrate this principle at two different levels. The synthetic example demonstrates the behavior of the method in a controlled setting, while the anatomical data demonstrate its ability to refine correspondence across substantially varying surfaces. In particular, the experiments show that points propagated from a single template can be iteratively refined across the entire collection, producing a common sampling of the shapes without requiring a separate pairwise registration for every surface.

The framework also suggests several directions for future work. A natural theoretical extension is to establish convergence of the finite-sample HDM eigenspaces to the corresponding continuous horizontal diffusion eigenspaces under increasingly dense sampling. Such a result would connect the perturbation theory developed here with the asymptotic theory of HDM and provide a direct consistency result for the shape-space coordinates used by IRSR. Further extensions could incorporate more general noise models, nonuniform sampling, and other classes of geometric data beyond surfaces.

More broadly, the results suggest that registration and shape-space construction need not be treated as separate problems. The geometry learned from the collection can itself serve as the mechanism for establishing correspondence, while the resulting correspondence can refine the geometry on which the representation is built. IRSR provides one realization of this principle, in which correspondence emerges from the collective geometry of the shapes rather than being imposed through independent pairwise alignments.

\section*{Acknowledgments}
Co-author Ingrid Daubechies is grateful to the Simons Foundation under Grant Math+X 400837  for supporting this research. We thank Rui Xin for his early exploration of the potential of this research direction as part of his senior thesis at Duke University. The proof development and the preparation of this paper were assisted by ChatGPT. The authors take full responsibility for the contents of the paper.


\end{document}